\documentclass[12pt, a4paper]{amsart}
\usepackage{amsfonts,amsmath, amssymb, amsthm,amscd,mathtools,multicol,tikz, tikz-cd,caption,mathrsfs,cite}
\usepackage{pgf}
\usepackage{booktabs}
\usepackage[margin=1in]{geometry}

\usepackage[normalem]{ulem}
\usetikzlibrary{arrows,chains,matrix,positioning,scopes}
\usepackage{graphicx}
\usepackage{float}
\usepackage{enumitem}
\usepackage[colorlinks=true, linkcolor=blue, citecolor=blue, urlcolor=blue]{hyperref}

\usepackage{fullpage}

\usepackage{kerkis}
\makeatletter
\makeindex

\newtheorem{theorem}{Theorem}[section]

\newtheorem{fact}[theorem]{Fact}
\newtheorem{claim}[theorem]{Claim}
\newtheorem{proposition}[theorem]{Proposition}
\newtheorem*{theorem*}{Theorem} 
\newtheorem{corollary}[theorem]{Corollary}
\newtheorem{definition}[theorem]{Definition}
\newtheorem{lemma}[theorem]{Lemma}
\newtheorem{remark}[theorem]{Remark}
\newtheorem{setup}[theorem]{Setup}
\theoremstyle{remark}
\newtheorem{example}[theorem]{Example} 
 
\newtheorem*{conjecture*}{\bf{Conjecture}}
\newtheorem{question}[theorem]{\bf Question}
   
\numberwithin{equation}{section}
\newtheorem*{claim*}{Claim}

\newcommand{\bt}{\begin{theorem}}
	\newcommand{\et}{\end{theorem}}
\newcommand{\bts}{\begin{theorem*}}
	\newcommand{\ets}{\end{theorem*}}
\newcommand{\bco}{\begin{corollary}}
	\newcommand{\eco}{\end{corollary}}
\newcommand{\bd}{\begin{definition}}
	\newcommand{\ed}{\end{definition}}
\newcommand{\bp}{\begin{problem}}
	\newcommand{\ep}{\end{problem}}
    \newcommand{\bs}{\begin{setup}}
\newcommand{\es}{\end{setup}}
\newcommand{\bl}{\begin{lemma}}
	\newcommand{\el}{\end{lemma}}
\newcommand{\bprop}{\begin{proposition}}
	\newcommand{\eprop}{\end{proposition}}
   \newcommand{\br}{\begin{remark}}
	\newcommand{\er}{\end{remark}}
\newcommand{\bpf}{\begin{proof}}
	\newcommand{\epf}{\end{proof}}
\newcommand{\bex}{\begin{example}}
	\newcommand{\eex}{\end{example}}

\newcommand{\y}{\eta}

\begin{document}

    \title{Jahan-Zheng Conjecture on Linear Quotients and Componentwise Linear Quotients }
	\author{Mansi Mittal and Kumari Saloni}
\thanks{ The first author is supported by a UGC fellowship NTA Ref. No. 201610030717, Govt. of India.}
 \thanks{Both authors declare equal contribution in this work}
 
	\address{Department of Mathematics, Indian Institute of Technology Patna, Bihar, $801106$, India}
\email{ksaloni@iitp.ac.in}

\address{Department of Mathematics, Indian Institute of Technology Patna, Bihar, $801106$, India}
\email{mansi_2321ma02@iitp.ac.in}

	\begin{abstract}
A question posed by Jahan and Zheng asks whether a monomial ideal with componentwise linear quotients admits linear quotients. In this paper, we answer this question negatively by constructing two counterexamples, one of which is indeed squarefree. On the positive side, we introduce two conditions $\ref{c1}$ and $\ref{c2}$, on the unique minimal monomial generating set of a monomial ideal \(I \subseteq K[x_1, \dots, x_n]\), and prove that $I$ admits linear quotients whenever it has componentwise linear quotients and satisfies both $\ref{c1}$ and $\ref{c2}$. On a different note, methods discussed in this paper also enable us to prove that neither the independence complex nor the total cut complex of the grid graph \(P_{n,m}\) is shellable.
\end{abstract}	
	\maketitle
\section{Introduction}\label{Intro} 
Let $S=K[x_1,\ldots,x_n]$ be the polynomial ring in $n$ variables over an arbitrary field $K$. A graded ideal $I \subseteq S$ is said to have {\it{linear quotients}} if there exists an ordering $f_1, \ldots, f_{\mu(I)}$ of its minimal homogeneous generators such that the colon ideals $\left(f_1, \ldots, f_{i-1}\right): f_i$ are generated by a subset of the variables for each $i=2, \ldots, \mu(I)$. The property of having linear quotients depends on the choice of ordering of the minimal generators of $I$. An order of the minimal generators of $I$ for which $I$ has linear quotients is called an {\it{admissible order}}. The notion of ideals with linear quotients was introduced by Herzog and Takayama \cite{MR1918513} while studying free resolutions of monomial ideals as iterated
mapping cones. Examples of such classes of
ideals are stable ideals, matroidal ideals, and
polymatroidal ideals. In the squarefree case, linear quotients are closely
related to shellability. A simplicial complex $\Delta$ is shellable if and only
if the Stanley-Reisner ideal $I_{\Delta^{\vee}}$ of its Alexander dual $\Delta^{\vee}$ has linear quotients
\cite[Theorem 1.4]{herzog2004dirac}.

For \(j \geq 0\), let \(I_{\langle j \rangle}\) denote the monomial ideal generated by the monomials of degree \(j\) belonging to \(I\). We say that \(I\) has \emph{componentwise linear quotients} if \(I_{\langle j \rangle}\) has linear quotients for all \(j\). In \cite [Theorem 2.7]{MR2557882},  Jahan and Zheng proved that if a monomial ideal $I$ has linear quotients, then it has componentwise linear quotients. They raised the converse of this statement as an open question.
 \begin{question}\label{Question}
   If a monomial ideal has componentwise linear quotients, then does it
admit linear quotients?   
 \end{question}
 
 For a monomial ideal $I \subseteq S$, we denote the unique minimal set of monomial
generators of $I$ by $G(I)$. In \cite[Proposition 2.9]{MR2557882}, it was proved that if a monomial ideal $I$ has componentwise linear quotients and for each component $I_{\langle j\rangle}$, there exists an admissible order $\sigma_j$ of $G\left(I_{\langle j\rangle}\right)$ with the property that the elements of $G\left(\mathfrak{m} I_{\langle j-1\rangle}\right)$ form the initial part of $\sigma_j$ then $I$ has linear quotients. An analogous criterion for ideals with support-componentwise linear quotients, stated in terms of support-degree, is given in \cite[Proposition 3.17]{shen2014monomial}.

In \cite[Theorem 2.9 and Theorem 3.8]{bandari2023ideals}, Bandari and Qureshi
proved that Question \ref{Question} has an affirmative answer for two classes of ideals, namely componentwise polymatroidal ideals in $K[x, y]$ and componentwise polymatroidal ideals with the strong exchange property. Later, Ficarra \cite{ficarra2025shellability} proved that componentwise polymatroidal ideals have linear quotients, which settles Question \ref{Question} for this class of ideals. In \cite[Theorem 4.3]{mittal2026squarefree}, the authors answered Question \ref{Question}  positively for squarefree monomial ideals minimally
generated by monomials of distinct degrees.

In this paper we show that the answer to Question \ref{Question} is negative in
general, even in the squarefree case, (see Section \ref{CE}). This naturally leads to the problem of
finding monomial ideals for which Question \ref{Question} has a positive
answer. For this purpose, we consider the following two conditions on the set  $G(I)$, (see Setup \ref{conditions}):
\begin{enumerate}
  \item[(C1)] for $u,v\in G(I)$ with $\mathrm{deg}(u)\le \mathrm{deg}(v)$, we have
        $\gcd((u:v),\,v)=1$;
  \item[(C2)] for distinct $u,v,w\in G(I)$ with $\mathrm{deg}(w)\le \mathrm{deg}(u)=\mathrm{deg}(v)$,
        the monomial $(u:v)$ does not divide the monomial $(w:v)$.
\end{enumerate}
The statement of our main result is the following.
\begin{theorem}\label{maintheorem}
    Let $I\subseteq S$ be a monomial ideal. Suppose the unique minimal monomial generators of $I$ satisfy
      the conditions $\ref{c1}$ and $\ref{c2}$. 
   If  $I$ has componentwise linear quotients then $I$ has linear quotients.
\end{theorem}
In the course of proof, we introduce the notions of primitive nonlinear colon (pnc) index pair  and nonadmissible elements with respect to a pnc index pair, (see Definition \ref{pnc} and Definition \ref{elements}).  Let $d$ be the maximum degree of the elements of $G(I)$. We show that if $I$ does
not have linear quotients, then the component
$I_{\langle d\rangle}$ contains nonadmissible elements. The presence of these
elements does not allow any arbitrarily chosen order of $G(I_{\langle d\rangle})$ to form an
admissible order. Hence $I_{\langle d\rangle}$ does not have linear quotients, which
is a contradiction to the hypothesis. Our proof provides a formalization of the methods discussed in \cite{mittal2026squarefree}.

In order to obtain ideals for which the hypotheses of Theorem \ref{maintheorem} are satisfied, we analyze the conditions $\ref{c1}$ and $\ref{c2}$. The monomials in $G(I)$ satisfy $\ref{c1}$ if and only if for all $u,v\in G(I)$ with
  $u\neq v$ and $\mathrm{deg}(u)\leq\mathrm{deg}(v)$, we have that the exponent of $x$ in $u$ does not exceed  that in $v$ for all $x \in \mathrm{supp}(\gcd(u,v))$, (see Lemma \ref{compatibe}). 
A squarefree monomial ideal minimally
generated in distinct degrees satisfy both $\ref{c1}$ and $\ref{c2}$.
Hence, 
we recover the main result of \cite[Theorem 4.3]{mittal2026squarefree}.

In  \cite{Alesandroni2014MinimalRO}, Alesandroni introduced \emph {dominant ideals} as an extension
of complete intersection ideals, and characterized them as the monomial ideals for
which the Taylor resolution is minimal. It follows from Lemma \ref{compatibe} that dominant ideals
satisfy $\ref{c2}$.  Also, Welte and Alesandroni \cite{welte2026minimal}  introduced $2$-dominant ideals,
which are the monomial ideals in which no minimal generator divides the
least common multiple of two other minimal generators. Every dominant ideal with at least
three minimal generators is $2$-dominant, and the Taylor resolution of a
$2$-dominant ideal is minimal in its first two steps. It is easy to see that 2-dominant ideals satisfy $\ref{c2}$. We introduce
\emph{partially dominant ideals} (Definition \ref{def:CE-PV} \eqref{pdv}) 
and show
that they  satisfy $\ref{c2}$. We have
the following implications: 

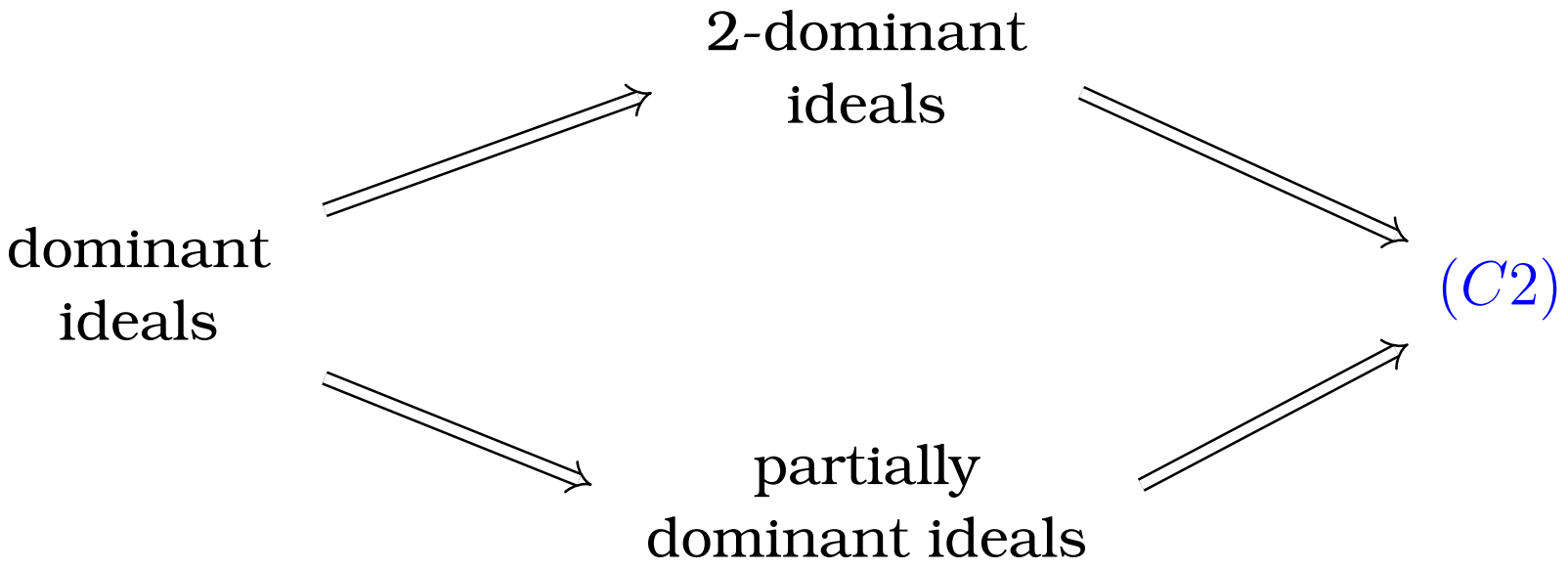
\[
\begin{tikzcd}[row sep=tiny, column sep=huge]
    & \begin{tabular}{c} 2-dominant \\ ideals \end{tabular} 
        \arrow[dl, Leftarrow, start anchor={[yshift=-4pt]west}] 
        \arrow[dr, Rightarrow, start anchor={[yshift=-4pt]east}] & \\
    \begin{tabular}{c} dominant \\ ideals \end{tabular} 
        \arrow[dr, Rightarrow, end anchor={[yshift=4pt]west}] & & \ref{c2}
        \arrow[dl, Leftarrow, end anchor={[yshift=4pt]east}] \\
    & \begin{tabular}{c} partially \\ dominant ideals \end{tabular} &
\end{tikzcd}
\]
It is evident by Remark
\ref{dom} and  Examples \ref{ex:sharp} and  \ref{bigger class c2},  none of the arrows can be reversed, and no  vertical arrow can be drawn in either direction.

For squarefree ideals, the partially dominant property  has a natural combinatorial interpretation. A
squarefree monomial ideal $I$ can be realized as the facet ideal of a simplicial
complex $\Delta_I$. Recall that a vertex of a simplicial complex $\Delta$ is
\emph{free} if it belongs to exactly one facet of $\Delta$ (see \cite[ Definition 3.2]{faridi2005cohen}).
We introduce the weaker notion of \emph{partially free vertex of a facet} and it follows from
Remark~\ref{dooomy} that $I$ is partially dominant if and only if every facet of $\Delta_I$ has a partially
free vertex. 
Hence,  facet ideals of such complexes form a class of ideals for which the notions of componentwise linear quotients and linear quotients coincide.

In the squarefree case,
$2$-dominant ideals also have a combinatorial interpretation. A squarefree monomial
ideal $I$ is $2$-dominant if and only if the family of sets formed by taking the support of each minimal generator of $I$
is a $2$-cover-free family \cite[p.80]{erdos1982families}. 
Hence, squarefree
monomial ideals arising from 2-cover-free families have componentwise linear
quotients if and only if they have linear quotients. An example is the edge
ideal $I$ of the clutter of lines of the Fano plane \cite{abdi2022clean}. 
Beyond the trivial case of \(I\) which is generated in a single degree, we show that the ideals obtained from \(I\) by  replacing
each variable $x_\ell$ with $x_\ell^{a_\ell}$, as in \cite{hibi2026componentwise}, satisfy
$\ref{c1}$ and $\ref{c2}$ for every choice of positive integers $a_\ell$, (see Example \ref{fano planes}). Lastly, Example \ref{lqs} demonstrates that neither the condition $\ref{c2}$ nor the partially
dominant property is necessary for a monomial ideal to have linear quotients. 

As an application of the 
fact that linear quotients implies componentwise linear quotients \cite[Theorem 2.7]{MR2557882}, we prove the following result on 
 the shellability of the independence complex of the grid graph
$P_{n,m}$. 
\begin{theorem} (Theorem \ref{indc})\label{shell of ind}
    Let $n,m >1$ be such that $n \cdot m$ is even. Then the independence complex of $P_{n,m}$ is not shellable.
\end{theorem}
The above result also follows from \cite[Lemma 2.8]{van2008shellable}.
However, our proof is different from the one in \cite{van2008shellable}. In \cite{bayer2025total}, Bayer et al. introduced total $k$-cut complexes of a graph $G$, $\Delta_k^{t}(G)$, in order to extend the theorems of Fröberg and of Eagon and Reiner on chordal graphs, (see \cite{Frberg1990OnSR}, \cite{eagon1998resolutions}, \cite{froberg2021stanley}) and proved that  $\Delta_k^{t}(G)$ is vertex decomposable whenever $G$ is chordal. 
The method of our proof of Theorem \ref{shell of ind} enables us to deduce the following result.
\begin{theorem}\label{nonshell}(Corollary \ref{totalcutcomplex})
   Let $n,m >1$ be such that $n \cdot m$ is even. Then $\Delta_{\frac{nm}{2}} ^{t} (P_{n,m})$  is not shellable.  
\end{theorem}
This paper is organized as follows. In Section \ref{CE}, we discuss counterexamples to Question \ref{Question}. In
Section \ref{Lemma}, we recall some basic facts concerning linear quotients and prove
some lemmas about the generators of certain colon ideals. As a consequence, we recover
\cite[Proposition 2.9]{MR2557882} (see Corollary \ref{jz result}). In
Section \ref{Nd}, we introduce nonadmissible elements and prove certain facts about them which are crucial for the proof of
Theorem \ref{maintheorem}. We also set up the hypotheses for our main result 
(Setup \ref{conditions}).  In Section \ref{mainresults}, we prove
Theorem \ref{maintheorem} and study the classes of ideals satisfying
$\ref{c1}$ and $\ref{c2}$. In Section \ref{shellability}, we
prove Theorems \ref{shell of ind} and \ref{nonshell}. We acknowledge the use of Macaulay2 \cite{GS} package \cite{SimplicialDecomposabilityArticle} for computing examples in this paper. 

{\bf{Notation.}} We write $\mathfrak{m}=\left(x_1, \ldots, x_n\right)$ for the graded maximal ideal of $S$. For two monomials $u_1, u_2\in S$, the notation $(u_1:u_2)$ will mean either the monomial $\frac{u_1}{\gcd(u_1,u_2)}$ or the ideal generated by $\frac{u_1}{\gcd(u_1,u_2)}$ in $S$, depending on the context. We will denote the exponent of $x_t$ in a monomial $u $ by 
$e_{u}{(x_t)}= \max\{i ~|~ x_{t}^{i} ~\text{divides}~ u\}$. We refer to \cite{MR2724673} for any undefined terms.

\section{Counterexamples}\label{CE}
The purpose of this section is to show that the answer to Question 1.1 is negative in general. We first give an explicit monomial ideal that has componentwise linear quotients but does not have linear quotients (Example \ref{ex:nonsqfree}). We then give a squarefree monomial ideal with the same property (Example \ref{one b.e}), which shows that the answer remains negative even in the best-behaved setting of squarefree monomial ideals. 

\begin{example}\label{ex:nonsqfree}
Let $S=K[x_1,\dots,x_7]$ be a polynomial ring and let
\begin{align*}
I=(\,&x_2x_3x_4x_5,\ x_2x_3x_4x_6,\ x_1x_2x_3x_7^2,\ x_1x_2x_4x_7^2,\ x_1x_3x_4x_7^2,\
       x_1x_2x_5x_7^2,\ x_3x_4x_5x_7^2,\\
     &x_1x_3x_6x_7^2,\ x_1x_5x_6x_7^2,\ x_4x_5x_6x_7^2,\ x_2x_4x_6x_7^2\,)
\end{align*}
be a  monomial ideal in $S$ with generators labelled as $u_1,\dots,u_{11}$,
respectively. We claim that $I$ does not have
linear quotients. By using  \cite[Lemma 3.5]{seyed2018symbolic}, it is enough to show that  the polarization $I^{\mathrm{pol}}$ of $I$ does not have linear quotients.
We have 
\begin{align*}
I^{\mathrm{pol}}=(\,&x_2x_3x_4x_5,\ x_2x_3x_4x_6,\ x_1x_2x_3x_7x_8,\ x_1x_2x_4x_7x_8,\
       x_1x_3x_4x_7x_8,\ x_1x_2x_5x_7x_8,\\
     &x_3x_4x_5x_7x_8,\ x_1x_3x_6x_7x_8,\ x_1x_5x_6x_7x_8,\ x_4x_5x_6x_7x_8,\
       x_2x_4x_6x_7x_8\,)
\end{align*}
in $T=K[x_1,\dots,x_8]$. The  simplicial complex $\Delta$ attached to $I^{\mathrm{pol}}$ such that $I^{\mathrm{pol}}=I_{\Delta^{\vee}}$ is
\begin{align*}
\Delta=\langle\,&\{1,6,7,8\},\ \{1,5,7,8\},\ \{4,5,6\},\ \{3,5,6\},\ \{2,5,6\},\ \{3,4,6\},\\
&\{1,2,6\},\ \{2,4,5\},\ \{2,3,4\},\ \{1,2,3\},\ \{1,3,5\}\,\rangle .
\end{align*}
Using Macaulay2 \cite{GS} package\cite{SimplicialDecomposabilityArticle}, one checks that $\Delta$ is not shellable. Hence, it follows from \cite[Proposition 8.2.5]{MR2724673} that 
$I^{\mathrm{pol}}$ does not have linear quotients.
We now show that $I$ has componentwise linear quotients. We have
\[
I_{\langle 4\rangle}=(u_1,u_2)=(x_2x_3x_4x_5,\ x_2x_3x_4x_6)
\]
 has linear quotients trivially. Next,
\begin{align*}
I_{\langle 5\rangle}=(\,&u_3,\dots,u_{11},\
 x_1x_2x_3x_4x_5,\ x_2^2x_3x_4x_5,\ x_2x_3^2x_4x_5,\ x_2x_3x_4^2x_5,\ x_2x_3x_4x_5^2,\
 x_2x_3x_4x_5x_6,\\ &x_2x_3x_4x_5x_7,\
 x_1x_2x_3x_4x_6,\ x_2^2x_3x_4x_6,\ x_2x_3^2x_4x_6,\ x_2x_3x_4^2x_6,\ x_2x_3x_4x_6^2,\
 x_2x_3x_4x_6x_7\,)
\end{align*}
has linear quotients with an admissible order
\begin{align*}
(\,&x_1x_2x_3x_4x_6,\ x_2x_3x_4x_5x_6,\ x_2x_3x_4x_6^2,\ x_2x_3x_4x_6x_7,\ u_{11},\ u_{10},\ u_9,\ x_2x_3x_4^2x_6,\\
&u_4,\ u_6,\ x_2^2x_3x_4x_6,\ u_3,\ x_2x_3^2x_4x_6,\ u_8,\ u_5,\ u_7,\ x_2x_3x_4x_5x_7,\ x_2^2x_3x_4x_5,\\
&x_2x_3x_4x_5^2,\ x_2x_3^2x_4x_5,\ x_2x_3x_4^2x_5,\ x_1x_2x_3x_4x_5\,).
\end{align*}
Moreover, $I_{\langle j+1\rangle}=\mathfrak{m}I_{\langle j\rangle}$ for all $j\ge 5$.
It follows from \cite[Lemma~2.5]{MR2557882} that $I_{\langle j\rangle}$ has linear quotients
for all $j\ge 5$. Therefore, $I$ has componentwise linear quotients but $I$ does not
have linear quotients.
\end{example}
\begin{example}\label{one b.e}
Let $S=K[x_1,..,x_9]$ be a polynomial ring and 
\begin{align*}
I=(\,&x_2x_6x_7x_8x_9,\ x_2x_4x_5x_7x_8x_9,\ x_2x_3x_4x_5x_8x_9,\ x_3x_4x_5x_6x_8x_9,\ x_3x_4x_5x_6x_7x_8,\\
&x_3x_4x_5x_6x_7x_9,\ x_2x_3x_4x_5x_6x_7,\ x_1x_2x_3x_4x_5x_7,\ x_1x_4x_5x_6x_7x_8,\ x_1x_2x_4x_5x_7x_8,\\
&x_1x_4x_5x_6x_7x_9,\ x_1x_4x_5x_6x_8x_9,\ x_1x_2x_4x_5x_6x_9,\ x_1x_2x_3x_4x_5x_9\,)
\end{align*} be a monomial ideal in $S$ with the generators labelled as $u_1,..,u_{14}$, respectively.  The simplicial complex $\Delta$ attached to $I$ such that $I=I_{\Delta^{\vee}}$ is
\begin{align*}
  \Delta=\langle\,&\{1,3,6\},\ \{1,6,7\},\ \{1,2,7\},\ \{1,2,9\},\ \{1,2,8\},\ \{1,8,9\},\ \{6,8,9\},\\
&\{2,3,9\},\ \{3,6,9\},\ \{2,3,8\},\ \{2,3,7\},\ \{3,7,8\},\ \{6,7,8\},\ \{1,3,4,5\}\,\rangle .  
\end{align*}
Using Macaulay2 \cite{GS} package \cite{SimplicialDecomposabilityArticle}, one checks that $\Delta$ is not shellable. Hence, it follows from \cite[Proposition 8.2.5]{MR2724673} that 
$I$ does not have linear quotients.
We now show that $I$ has componentwise linear quotients.  We have 
  $I_{\langle 5 \rangle}= (x_2x_6x_7x_8x_9)$ has linear quotients trivially and 
  \begin{align*}
I_{\langle 6 \rangle}=(\,&u_2,\ldots,u_{14},\ x_2x_4x_6x_7x_8x_9,\ x_1x_2x_6x_7x_8x_9,\ x_2x_3x_6x_7x_8x_9,\ x_2x_5x_6x_7x_8x_9,\\
&x_2^2x_6x_7x_8x_9,\ x_2x_6^2x_7x_8x_9,\ x_2x_6x_7^2x_8x_9,\ x_2x_6x_7x_8^2x_9,\ x_2x_6x_7x_8x_9^2\,).
\end{align*}
Using the Macaulay2 \cite{GS} package \cite{SimplicialDecomposabilityArticle}, one checks that  $I_{\langle 6 \rangle}$ has linear quotients with   admissible order
\begin{align*}
(\,&u_8,\ u_7,\ u_{10},\ u_9,\ u_5,\ u_{14},\ u_6,\ u_{11},\ u_{13},\ u_{12},\ u_4,\ u_3,\ u_2,\ x_2x_4x_6x_7x_8x_9,\\
&x_1x_2x_6x_7x_8x_9,\ x_2x_3x_6x_7x_8x_9,\ x_2x_5x_6x_7x_8x_9,\ x_2^2x_6x_7x_8x_9,\ x_2x_6^2x_7x_8x_9,\\
&x_2x_6x_7^2x_8x_9,\ x_2x_6x_7x_8^2x_9,\ x_2x_6x_7x_8x_9^2\,).
\end{align*}
 Moreover, $I_{ \langle j+1 \rangle }= \mathfrak{m} I_{\langle j \rangle} ~\text{for any} ~~j \geq 6.$
 It follows from  \cite[Lemma 2.5]{MR2557882} that
$I_{\langle j+1 \rangle}$ has linear quotients for all $j \geq 6$. Therefore, $I$ has componentwise linear quotients.

  \end{example}

\section{Key Lemmas on Colon Ideals}\label{Lemma} 
We begin this section by gathering some standard facts that will be frequently used in our arguments throughout the paper. Furthermore, we find the generators of some colon ideals that are relevant for our main proof later.

\begin{proposition}\label{gcd}
    Let $u_1$, $u_2$ and $M$ be monomials. Then $$\gcd(Mu_1,u_2)= \gcd(u_1,u_2) \gcd(M, (u_2:u_1)).$$ In particular, if $\gcd(M,u_1)=1$ then $\gcd(Mu_1,u_2)= \gcd(u_1,u_2)\gcd(M,u_2).$
\end{proposition}
\begin{proof}
    We can write 
    $$u_1= \gcd(u_1,u_2) (u_1:u_2) ~\text{and}~ u_2= \gcd(u_1,u_2)(u_2:u_1).$$
    Observe that $\gcd((u_1:u_2), (u_2:u_1))=1$. Now consider
    \begin{eqnarray*}
          \gcd (Mu_1,u_2)&=& \gcd \left(M (u_1:u_2) \gcd(u_1,u_2) , (u_2:u_1) \gcd(u_1,u_2)\right) \\
          &=& \gcd(u_1,u_2) \gcd \left(M(u_1:u_2), (u_2:u_1) \right)\\
         &=& \gcd(u_1,u_2)  \gcd(M, (u_2:u_1)).
    \end{eqnarray*}
    Now, if $\gcd(M,u_1)=1,$ then $\gcd(M,(u_2:u_1))=\gcd(M,u_2)$ which gives the second statement.
\end{proof}
\begin{fact}\label{fact 2.1}\leavevmode
\begin{enumerate}[label=(\arabic*)]
    
    \item \label{fact-2} Let $I$ and $J$ be monomial ideals. Then the colon ideal $I:J$ is a monomial ideal and 
    $$
I: J=\bigcap_{v \in G(J)} I:(v).
$$ Moreover, $(u:v)= \frac{u}{\gcd(u,v)}$ and $ \{\frac{u}{\gcd(u,v)}| u \in G(I)\}$ is a set of generators for $I:(v)$.
\item \label{fact-5} Let $I$ and $J$ be monomial ideals and let $v$ be  a monomial.  Then $(I+J): v= (I:v)+(J:v).$

\item  \label{fact-3} Suppose $I \subseteq S $ is a monomial ideal with linear quotients. Then by \cite[Lemma 2.1]{MR2557882}, there exists a degree increasing admissible order for $G(I)$. Also, it follows from  \cite[Lemma 2.5]{MR2557882} that $\mathfrak{m}I$  has linear quotients.
\item \label{lq clq}\cite[Theorem 2.7]{MR2557882} Let $I \subseteq S$ be a monomial ideal. If $I$ has linear quotients, then $I$ has componentwise linear quotients.


\end{enumerate}
\end{fact}
For the rest of this section, let $u_1$ and $u_2$ be  monomials in $S$ with $\mathrm{deg}(u_1) = d$ and $\mathrm{deg}(u_2) = d+e$, where $e \geq 0$, such that $u_1$ does not divide $u_2.$ 
\begin{lemma}\label{nonlinear 1}
    Suppose  $(u_1:u_2)$ is nonlinear and $\mathrm{deg}(u_1) \leq \mathrm{deg}(u_2)$. Then  $(u_2 : u_1)$  is nonlinear.
    \end{lemma}
\begin{proof}
Since  $(u_1:u_2)= \frac{u_1}{\gcd(u_1,u_2)}$, we have $$2 \leq \mathrm{deg}(u_1:u_2)= \mathrm{deg}(u_1)- \mathrm{deg}(\gcd(u_1,u_2))\leq \mathrm{deg}(u_2)-\mathrm{deg}(\gcd(u_1,u_2))= \mathrm{deg}(u_2:u_1).$$
Hence, $\mathrm{deg}(u_2:u_1) \geq 2$, so $(u_2:u_1)$ is nonlinear.   
\end{proof}

\begin{lemma}\label{new-1}
Suppose $\mathrm{deg}(u_1)<\mathrm{deg}(u_2).$ Then we have the following assertions.   
\begin{enumerate}[label=(\arabic*)]
    \item \label{sfm 2*}  The monomial $(u_2:u_1)$ is  nonlinear with $\mathrm{deg}(u_2:u_1) \geq e+1.$
    \item \label{sfmmmm1}
 There exists a variable $x_t  \in supp(u_2)$ such that $e_{u_2}{(x_t)} > e_{u_1}{(x_t)}$.
 \item \label{sfm 1}
For $ k\geq 1$, we have $(\mathfrak{m}^{k}u_1: u_2)\subseteq(u_1 :u_2)$ and equality holds if  $1\leq k\leq e.$
\end{enumerate}
\end{lemma}
   \begin{proof}\leavevmode
   \begin{enumerate}[label=(\arabic*)]
       \item 
  We have $\mathrm{deg} (\gcd(u_1, u_2))=\mathrm{deg} (u_{1})-\mathrm{deg} (u_1: u_2)\leq d-1$. On the other hand,  since
$(u_2:u_1)= \frac{u_2}{\gcd(u_2, u_1)}$ , we obtain
\begin{align*}
    \mathrm{deg}(u_2:u_1)&=\mathrm{deg}(u_2)-\mathrm{deg}(\gcd(u_2,u_1))\\
    &\geq d+e-(d-1)= e+1 > 1.
   \end{align*}
Hence, $(u_2:u_1)$ is nonlinear.
\item Suppose, to the contrary, that there does not exist  $x_t\in supp(u_2)$ such that $e_{u_2}{(x_t)} > e_{u_1}{(x_t)}$. Then  $e_{u_2}{(x_j)} \leq e_{u_1}{(x_j)}$ for all $ 1 \leq j \leq n$ and hence 
$$ \mathrm{deg}(u_2)= \sum_{i=1}^n e_{u_2}{(x_i)}  \leq \sum_{i=1}^n e_{u_1}{(x_i)} \leq \mathrm{deg}(u_1)$$
 which is a contradiction.
 \item Let $v \in (\mathfrak{m}^{k}u_1:u_2)$ be a monomial. Then
$vu_2= wu_1 ~\text{for some monomial} ~  w \in \mathfrak{m}^{k}.$
Then $$v=\frac{wu_1}{u_2}= \frac{w \gcd(u_1,u_2)(u_1:u_2)}{\gcd(u_1,u_2)(u_2:u_1)}= \frac{w}{(u_2:u_1)}  (u_1:u_2).$$
Since $v$ is a monomial,  $(u_2:u_1)$ must divide $w$. Hence, we have $v \in (u_1:u_2)$. We conclude that $(m^{k}u_1:u_2) \subseteq (u_1:u_2)$.

Now suppose that $1 \leq k \leq e$. We show by induction on $k$ that $(u_1:u_2) \subseteq (\mathfrak{m}^{k} u_1:u_2)$.
Suppose $k=1$.
 Since $\mathrm{deg}(u_2) >\mathrm{deg}(u_1)$, it follows from Lemma \ref{new-1}~ \ref{sfmmmm1} that there exists   $x_t\in supp(u_2)$ such that $e_{u_2}{(x_t)} > e_{u_1}{(x_t)}$. 
Now  consider $x_tu_1 \in  \mathfrak{m}u_1$ and
 $$(x_tu_1:u_2) = \frac{x_t u_1}{\gcd(x_tu_1,u_2)}.$$
By Proposition \ref{gcd}, we have that $\gcd(x_tu_1,u_2)= \gcd(x_t,(u_2:u_1))\gcd(u_1,u_2)= x_t \gcd(u_1,u_2)$.
 Therefore $(x_tu_1:u_2)= \frac{x_tu_1}{x_t \gcd(u_1,u_2)}=(u_1:u_2)$.
 Hence, for $k=1$, we have $(u_1:u_2) \subseteq (\mathfrak{m}u_1:u_2)$.
 Now suppose $1< k\leq e$ and assume, by the induction hypothesis that  $(\mathfrak{m}^{k-1}u_1:u_2)= (u_1:u_2).$ Suppose that  $G(\mathfrak{m}^{k-1}u_1) = \{w_1, \cdots , w_r\}$. Then
$$G(\mathfrak{m}^{k-1}u_1:u_2) = \left(\frac{w_1}{\gcd(w_1,u_2)}, \cdots, \frac{w_r}{\gcd(w_r,u_2)}\right).$$ 
By the induction hypothesis, there exists a $j \in \{1,2, \cdots, r\}$ such that $$(w_j:u_2)=\frac{w_j}{\gcd(w_j,u_2)}= (u_1:u_2).$$ Since,   $\mathrm{deg}(u_2) =d+e> d+ k-1=\mathrm{deg}(w_j)$. Then again, by using Lemma \ref{new-1} ~\ref{sfmmmm1} there exists $x_t \in supp(u_2)$ such that $e_{u_2}{(x_t)} > e_{w_j}{(x_t)}$. Then  $(x_tw_j:u_2)=(w_j:u_2)=(u_1:u_2)$. 
Hence, $(\mathfrak{m}^ku_1:u_2)=(u_1:u_2).$\qedhere

\end{enumerate}
\end{proof}
As an immediate consequence of Lemma \ref{new-1} \ref{sfm 1}, we recover the following
result of Jahan and Zheng \cite[Proposition 2.9]{MR2557882}.

\begin{corollary}\label{jz result}
Let $I$ be a monomial ideal with componentwise linear quotients. Suppose that for each component $I_{\langle a \rangle}$,  there
exists an admissible order $\sigma_a$ of $G(I_{\langle a\rangle})$ with the property that the elements of
$G(\mathfrak{m} I_{\langle a-1\rangle})$ form the initial part of $\sigma_a$. Then $I$ has linear quotients.
\end{corollary}

\begin{proof}
Let $d_1<\cdots<d_t$ be all the degrees of the elements of $G(I)$. For each $a\in \{d_1,\ldots,d_t\}$, set
\[
\mathcal{G}_a=\{u\in G(I)|\ \mathrm{deg} (u) =a\}.
\]
Then we have
\[
G(I_{\langle a\rangle})=G(\mathfrak{m}I_{\langle a-1\rangle})\cup \mathcal{G}_a .
\]
By assumption, $I_{\langle a\rangle}$ has an admissible order of the form
\begin{equation}\label{equationnnnnnn}
    w_1^{(a)},\dots,w_q^{(a)},\ v_1^{(a)},\dots,v_s^{(a)},
\end{equation}
where $\{w_1^{(a)},\dots,w_q^{(a)}\}=G(\mathfrak{m}I_{\langle a-1\rangle})$ and $\{v_1^{(a)},\dots,v_s^{(a)}\}=\mathcal{G}_a$. Observe that $G(I)= \mathcal{G}_{d_1} \cup \mathcal{G}_{d_2}\cup \cdots \cup \mathcal{G}_{d_t}$. We order $G(I)$ by listing first the elements of $\mathcal{G}_{d_1}$, then those of $\mathcal{G}_{d_2}$,  and so on, and within the same degree, we order the elements of each $\mathcal{G}_a$ as listed in the admissible order \eqref{equationnnnnnn} above, that is, in the order $v_1^{(a)},\dots,v_s^{(a)}$. We show that this is an admissible order of $G(I)$. Fix $a\in\{d_1,\dots,d_t\}$ and $v_j^{(a)}\in\mathcal{G}_a$.  The elements which appear before $v_j^{(a)}$ in the order are of two kinds:
\begin{enumerate}[label= (\roman*),ref=(\roman*)]
\item the elements of $G(I)$ of degree less than $a$, which generates the ideal
$
J_a=\big(u\in G(I)|\ \mathrm{deg}(u)<a\big) ~\text{and}
$
\item  the elements $v_1^{(a)},\dots,v_{j-1}^{(a)}$ of $\mathcal{G}_a$.
\end{enumerate}
We show that $\big(J_a+(v_1^{(a)},\dots,v_{j-1}^{(a)})\big):v_j^{(a)}$ is generated by variables. 
First, we claim that 
\begin{equation}\label{eq:claim}
J_a:v_j^{(a)}=\mathfrak{m}I_{\langle a-1\rangle}:v_j^{(a)} .
\end{equation}

Every monomial of $I_{\langle a-1\rangle}$ is divisible by an element of $G(I)$ of degree at most $a-1$, so $I_{\langle a-1\rangle}\subseteq J_a$, and hence $\mathfrak{m}\cdot I_{\langle a-1\rangle}\subseteq J_a$. Consequently, $\mathfrak{m} \cdot I_{\langle a-1 \rangle} :v_j^{(a)} \subseteq J_a:v_j^{(a)}$.
Now by using Fact \ref{fact 2.1}~\ref{fact-5}, we have  $$J_a:v_j^{(a)}=\displaystyle \sum_{u}(u:v_j^{(a)}),$$ where $u$ runs over the elements of $G(I)$ of degree less than $a$. Let $u$ be such an element of degree $b<a$. Then $\mathfrak{m}^{a-1-b}u\subseteq I_{\langle a-1\rangle}$, and so $\mathfrak{m}^{a-b}u\subseteq \mathfrak{m}I_{\langle a-1\rangle}$. Since $\mathrm{deg} (v_j^{(a)})-\mathrm{deg}(u)=a-b$,  Lemma \ref{new-1}~\ref{sfm 1} yields
$u:v_j^{(a)}=\mathfrak{m}^{a-b}u:v_j^{(a)}\subseteq \mathfrak{m}I_{\langle a-1\rangle}:v_j^{(a)}.$
We conclude that $J_a:v_j^{(a)}=\mathfrak{m}I_{\langle a-1\rangle}:v_j^{(a)} $. By Fact \ref{fact 2.1}~\ref{fact-5} and the above claim, we have 
\begin{align*}
\big(J_a+(v_1^{(a)},\dots,v_{j-1}^{(a)})\big):v_j^{(a)}
&=J_a:v_j^{(a)}+(v_1^{(a)},\dots,v_{j-1}^{(a)}):v_j^{(a)}\\
&=\mathfrak{m}I_{\langle a-1\rangle}:v_j^{(a)}+(v_1^{(a)},\dots,v_{j-1}^{(a)}):v_j^{(a)}\\
&= (w_1^{(a)},\dots,w_q^{(a)}):v_j^{(a)}+ (v_1^{(a)},\dots,v_{j-1}^{(a)}):v_j^{(a)}\\ &=(w_1^{(a)},\dots,w_q^{(a)},v_1^{(a)},\dots,v_{j-1}^{(a)}):v_j^{(a)}.
\end{align*}
The last ideal is the colon ideal at $v_j^{(a)}$ in the admissible order \eqref{equationnnnnnn} of $I_{\langle a\rangle}$, and hence it is generated by variables. Since $a$ and $v_j^{(a)}$ are arbitrary, the chosen order of $G(I)$ is admissible, and therefore $I$ has linear quotients.
\end{proof}
\begin{lemma}\label{monomial lemma}
  Suppose $\mathrm{deg}(u_1)<\mathrm{deg}(u_2)$ and the ideal $I=(u_1,u_2)\subseteq S$   does not have linear quotients. Then $\left(u_2 : x_{i_1}\cdots x_{i_e}u_1\right)$ is not a linear form for any choice of $1\leq i_1, \cdots, i_e \leq n.$
\end{lemma}
\begin{proof} Let $u_1= \displaystyle \prod_{i=1}^n x_i^{a_{i}}$ and $u_2= \displaystyle\prod_{i=1}^n x_i^{b_{i}}$ where $a_i,b_i \geq 0$. We will proceed by induction on $e= \mathrm{deg}(u_2)- \mathrm{deg}(u_1)$. Suppose $e=1$ and $I = \left(u_1,u_2\right)$ with $\mathrm{deg}(u_1)= d$, $\mathrm{deg}(u_2)= d+1$ does not have linear quotients which implies that $(u_1:u_2)$ and $(u_2:u_1)$ are not linear forms. Now for any $x_j$ with  $1\leq j\leq n,$

    \begin{align*}
    (u_2:x_ju_1) = \frac{u_2}{\gcd(u_2,x_ju_1)}&=
    \begin{cases}
    \frac{u_2}{\gcd(u_2,u_1) }  &\text{if}~ x_j \notin \mathrm{supp}(u_2)  \\[3pt]
    \frac{u_2}{\gcd(u_2,u_1) x_j}  &\text{if}~ x_j \in \mathrm{supp}(u_2)\setminus \mathrm{supp}(u_1)  \\[3pt]
    \frac{u_2}{\gcd(u_1,u_2)} &\text{if}~ x_j \in \mathrm{supp}(u_2) \cap \mathrm{supp}(u_1) , a_j+1 > b_j \\[3pt]
     \frac{u_2}{\gcd(u_1,u_2)x_j} &\text{if}~ x_j \in \mathrm{supp}(u_2) \cap \mathrm{supp}(u_1) , a_j+1 \leq b_j
    \end{cases}\\[4pt]
&=
\begin{cases}
 (u_2:u_1) &\text{if}~ x_j \notin \mathrm{supp} (u_2) \\[3pt]
 \frac{(u_2:u_1)}{x_j}  &\text{if}~ x_j \in \mathrm{supp} (u_2) \setminus \mathrm{supp}(u_1) \\[3pt]
 (u_2:u_1)  &\text{if}~ x_j \in \mathrm{supp}(u_2) \cap \mathrm{supp}(u_1) , a_j+1 > b_j \\[3pt]
 \frac{(u_2:u_1)}{x_j} &\text{if}~ x_j \in \mathrm{supp}(u_2) \cap \mathrm{supp}(u_1) , a_j+1 \leq b_j.
    \end{cases}
\end{align*}
By assumption we know that $(u_2:u_1)$ is not a linear form.
Suppose, if possible, $(u_2:u_1)/ x_j$  is a linear form. Then $\mathrm{deg}(u_2:u_1) =2$ and $
\mathrm{deg}(\gcd(u_2,u_1)) =  \mathrm{deg}(u_2)-\mathrm{deg} (u_2:u_1)=d+1-2 = d-1$ which gives $\mathrm{deg} (u_1:u_2)=\mathrm{deg}(u_1)-\mathrm{deg}(\gcd(u_2,u_1))=1$  which is a contradiction to our assumption. Therefore, $(u_2:x_ju_1)$ is not a linear form. 
Now  assume that $e>1$ and that the result holds for $e-1$. Let $I = \left(u_1,u_2\right)$ with $\mathrm{deg}(u_1)= d$, $\mathrm{deg}(u_2)= d+e$, and suppose that $I$ does not have linear quotients. 
Let $1\leq i_1,i_2, \cdots, i_e \leq n$ be an arbitrary choice of indices. We will show that $(u_2: x_{i_1} \cdots x_{i_e}u_1)$ is not a linear form. If none of $\{ x_{i_1}, \cdots, x_{i_e}\}$ belongs to $ \mathrm{supp}(u_2)$, then 
$$(u_2: x_{i_1}  \cdots x_{i_e}u_1)= \frac{u_2}{\gcd(u_2, x_{i_1}  \cdots x_{i_{e-1}}x_{i_e}u_1)}= \frac{u_2}{\gcd(u_2,u_1)}= (u_2:u_1)$$
 is not a linear form by assumption. 

Now suppose that atleast one of $\{ x_{i_1}, \cdots, x_{i_e}\} \in \mathrm{supp} (u_2)$. 
Without loss of generality, we may assume that $x_{i_e} \in $ $\mathrm{supp}(u_2)$ then $u_1'= x_{i_e}u_1$ is a  monomial. Define $I' = \left(u_1',u_2\right)$. Then $\mathrm{deg}(u_1')= d+1=d'$ and $\mathrm{deg}(u_2)= d+e = d'+(e-1)$. It follows from below Claim \ref{Iprime} that  $I'$ does not have linear quotients, so by the induction hypothesis, 
$(u_2: x_{i_1}  \cdots x_{i_{e-1}}u_1')=(u_2: x_{i_1} \cdots x_{i_e}u_1)$ is not a linear form. 
\begin{claim}\label{Iprime}
    $(u_1':u_2)$ and $(u_2: u_1')$ are not  linear forms.
\end{claim}
  \begin{proof}[Proof of the Claim]
  We have 
  \begin{align*}
  (u_1':u_2)= (x_{i_{e}}u_1:u_2)&= \frac {x_{i_{e}}u_1}{\gcd(x_{i_{e}}u_1,u_2)} \\
   &= \begin{cases}
   {(u_1:u_2)} &\text{if}~ x_{i_e} \notin \mathrm{supp} (u_1) \\
       x_{i_e}(u_1:u_2)  &\text{if}~ x_{i_e} \in \mathrm{supp} (u_1),  a_{i_e}+1 >b_{i_e} \\
       (u_1:u_2)&\text{if}~ x_{i_e} \in \mathrm{supp} (u_1), a_{i_e}+1  \leq b_{i_e}
         \end{cases}
\end{align*}
Hence, $(u_1':u_2)$ is not a linear form. Next, we consider 
\begin{align*}
    (u_2:u_1')= (u_2: x_{i_{e}}u_1)&=\frac{u_2}{\gcd(u_2, x_{i_{e}}u_1)}\\
     &= \begin{cases}
   { \frac{(u_2:u_1)}{x_{i_e}}} &\text{if}~ x_{i_e} \notin \mathrm{supp} (u_1)\\[3pt]
   \frac{(u_2:u_1)}{x_{i_e}} &\text{if}~ x_{i_e} \in \mathrm{supp} (u_1), a_{i_e}+1 <b_{i_e} \\[3pt]
    (u_2:u_1)&\text{if}~ x_{i_e} \in \mathrm{supp} (u_1), a_{i_e}+1  \geq b_{i_e}
         \end{cases}
\end{align*}
By assumption, $(u_2:u_1)$ is not a linear form. Moreover, since $(u_1:u_2)$ is not a  linear form,
$\mathrm{deg} \left(\gcd(u_1,u_2)\right)\leq d-2$, and hence $\mathrm{deg} \left(\frac{(u_2:u_1)}{x_{i_e}}\right)=\mathrm{deg} (u_2:u_1)-1=\mathrm{deg}(u_2)-\mathrm{deg} (\gcd(u_1,u_2))-1\geq d+e-(d-2)-1=e+1\geq 2$, that is, $\left(\frac{(u_2:u_1)}{x_{i_e}}\right)$ is not a linear form. Hence $(u_2: u_1')$ is not a linear form.
\end{proof} This completes the proof of the lemma.
\end{proof}

\section{Nonadmissible elements and nonadmissible fibers} \label{Nd}
In this section, we consider a  monomial ideal that does not have linear quotients and  isolate the minimal  monomial generators 
responsible for the failure of linearity. The minimal monomial generators are always written in a degree increasing order. For a fixed ordering, we 
introduce nonadmissible elements and nonadmissible fibers and establish some key results concerning them, which play a crucial role in the proof of our main result. Several examples are included to illustrate the definitions.

%



Let $u_1,u_2,\cdots,u_t\in S$ be the monomials, written in degree increasing order such that they form the minimal generating set of the ideal they generate. Suppose that $(u_1,u_2,$
$\cdots,u_{m-1}):u_t$ is nonlinear for some $2\leq m\leq t$. We have that
\begin{equation}\label{generators 2}
  G((u_1,~\cdots,~ u_{m-1}):u_t) \subseteq \{(u_1:u_t),~\cdots,~(u_{m-1}:u_t)\}.  
\end{equation}

Since $(u_1,u_2,$
$\cdots,u_{m-1}):u_t$ is not linear, its minimal monomial generating set 
contains a monomial of degree at least two. 
\begin{definition}\label{pnc}
 For the nonlinear quotient  $(u_1,$
$ \cdots, u_{m-1}):u_t $, we call $(i_0,t)$ the \emph{primitive nonlinear colon (pnc) index pair} if $1\leq i_0\leq m-1$ is the smallest index such that the monomial $(u_{i_0}:u_t)$ has degree at least  two and belongs to the minimal generating set of $(u_1, \cdots, u_{m-1}):u_t.$  
\end{definition}
Note that $(i_0,t)$ is a pnc index pair if and only if
\begin{enumerate}[label=(\roman*)]
 \item for any $1 \leq k \leq m-1$, if  the monomial $(u_k:u_t)$ is a factor of $(u_{i_0}:u_t)$, then $(u_k:u_t)=(u_{i_0}:u_t)$ and  
    \item for $k<i_0,$ the monomial $(u_k:u_t)$ is either a linear form  or does not belong to the minimal generating set of $(u_1, \cdots, u_{m-1}):u_t$.
\end{enumerate}

\begin{definition}\label{elements}

Let $(i_0,t)$ be the 
 pnc index pair for the nonlinear quotient 
$(u_1,\ldots,u_{m-1}):u_t.$

\begin{enumerate}[label=(\arabic*)]
\item The set  of indices 
 $$A(i_0,t)= \{i_0 \leq s \leq t ~|~ (u_{s}:u_t)= (u_{i_0}:u_t)\}$$ 
 is called \emph{the primitive nonlinear fiber with respect to $(i_0,t)$}.  

\item  The elements of the form $ M u_s$, where  $s \in A(i_0,t)$ and $M\in S$ is a monomial with $\mathrm{supp}(M) \subseteq \mathrm{supp}(u_t)$ and  $\mathrm{deg}(Mu_s)=\mathrm{deg}(u_t)$ are called \emph{nonadmissible elements with respect to $(i_0,t)$}. 
\end{enumerate}
\end{definition}
Note that $i_0 \in A(i_0,t)$. So, $A(i_0,t) \neq \emptyset$. The above definitions depend on the order of the monomials $u_1,\cdots,u_t.$
\begin{example}\label{example admissible}
    Let $I=\left( x^3, x^2y,xyz^2, yz^3, y^2zw\right)$ be a monomial ideal in $K[x,y,z,w]$ with generators labelled as $u_1,\cdots u_5$, respectively. We have 
    $(u_1,u_2,u_3,u_4):u_5=( x^2,xz,z^2)$ which is nonlinear. Here $(u_1 : u_5) = x^{3} $ is not a minimal generator of this colon ideal, whereas $(u_2 : u_5) = x^{2}$  is the nonlinear minimal generator with the smallest index. Hence the pnc index pair for the quotient $(u_1,u_2,u_3,u_4) : u_5$ is $(2,5)$, and the primitive nonlinear fiber is $A(2,5) = \{2\}$. The nonadmissible elements with respect to $(2,5)$ are $ x^2y^2, x^2yz \text{ and } x^2yw.$ However, if we consider the ordering as $u_1=x^2y$, $u_2=x^3$ and $u_3,u_4,u_5$ as above, then $(u_1:u_5)=x^2$  is the nonlinear minimal generator with the smallest index. Hence the pnc index pair for this ordering is $(1,5)$ with primitive linear fiber $A(1,5)=\{1\}$ and the nonadmissible elements with respect to $(1,5)$ are 
    $x^2y^2, x^2yz \text{ and } x^2yw.$ 
\end{example}
 \begin{remark}\label{Claim 5-new} Let $(i_0,t)$ be the 
 pnc index pair for the nonlinear quotient 
$(u_1,\cdots,u_{m-1}):u_t$ and 
 $Mu_s$ be a nonadmissible element with respect to $(i_0,t)$. Then, $\mathrm{deg}(u_t:Mu_s) \geq 2$  and
  $\mathrm{supp}(u_t: Mu_s) \subseteq \mathrm{supp}(u_t:u_s)$. 
\end{remark}
 \begin{proof}
Since $(u_s:u_t)=(u_{i_0} :u_t)$  is a monomial of degree at least two, and  $\mathrm{deg} (u_t)=\mathrm{deg}(Mu_s) \geq \mathrm{deg} (u_s)$, Lemma \ref{nonlinear 1} gives $\mathrm{deg}(u_t:u_s)\geq 2$.  Therefore, the ideal $(u_s,u_t) $ does not have linear quotients and Lemma \ref{monomial lemma} yields $\mathrm{deg}(u_t:Mu_s)\geq 2$. Now we will show that $\mathrm{supp}(u_t: Mu_s) \subseteq \mathrm{supp}(u_t:u_s)$. 
Consider 
\begin{eqnarray*}
   (u_t:Mu_s)&=& \frac{u_t}{\gcd(u_t, Mu_s)}\\ &=& \frac{u_t}{\gcd(u_s,u_t) \gcd(M, (u_t:u_s))}~~~\text{(using Proposition \ref{gcd} )}\\ &=& \frac{(u_t:u_s)}{\gcd(M, (u_t:u_s))}.
 \end{eqnarray*}
 
 Note that $\gcd(M, (u_t:u_s))$ divides $(u_t:u_s)$. Since $(u_t:Mu_s)$ is a monomial, it is clear that $\mathrm{supp}(u_t: Mu_s) \subseteq \mathrm{supp}(u_t:u_s)$ and we are done.
 \end{proof} 
For the rest of this section, we write $I$ for the ideal $(u_1,u_2,\ldots,u_t)\subseteq S$ and $\Gamma$ for the unique minimal monomial generating set of $I_{\langle \mathrm{deg}(u_t) \rangle}$.  
\begin{definition}
Let $(i_0,t)$ be the 
 pnc index pair for the nonlinear quotient 
$(u_1,\ldots,u_{m-1}):u_t$
and $\sigma$ be a nonadmissible element with respect to  $(i_0,t)$. We define the
    \emph{nonadmissible fiber} with respect to  $\sigma$  as   $T(\sigma)=\mathop\cup\limits_{i\geq 0}T_i$, where the sets $T_i$ are defined inductively as follows: 
 \begin{gather*}
T_0=\{\sigma\}  \text{ and }\\
T_{i+1}=\{ w \in \Gamma~~|(w:\sigma') \text{ is a linear form and it divides } (u_t:\sigma') \text{ for some }\sigma'\in T_{i}\}
\end{gather*}
for all $i\geq 0$.
\end{definition}
The next example illustrates the above definition. See \cite[Example 4.4]{mittal2026squarefree} for a similar calculation.  \begin{example}\label{example admissible2}
Let $I=(x^2z,\ x^2y,\ x^3w,\ y^2zw)$ be a monomial ideal in $K[x,y,z,w]$ with generators labelled as $u_1,\cdots,u_4$, respectively, written in degree increasing order. We have $(u_1,u_2,u_3):u_4= (x^2)$ which is nonlinear. Hence the pnc index pair for this ordering is $(1,4)$, and primitive nonlinear fiber is $A(1,4)= \{1,2\}$. The nonadmissible elements are $x^2yz,x^2z^2, x^2zw, x^2y^2, x^2yw$.

Let $\sigma= x^2y^2$. As $\Gamma$ is the minimal generating set of $I_{\langle 4\rangle}$, 
we have $\Gamma \subseteq G(\mathfrak{m}u_1)\cup G(\mathfrak{m}u_2)\cup\{u_3,u_4\}$, that is,
$$\Gamma=\{x^3z,\ x^2yz,\ x^2z^2,\ x^2zw,\ x^3y,\ x^2y^2,\ x^2yw,\ x^3w,\ y^2zw\}.$$
Here $u_t=u_4=y^2zw$ and $(u_4:x^2y^2)=zw$ is nonlinear. We now calculate the
nonadmissible fiber $T(\sigma)$. We have $T_0=\{x^2y^2\}$. Next,
$$T_1=\{\sigma_t\in\Gamma \mid (\sigma_t:x^2y^2) \text{ is linear and it divides } (y^2zw:x^2y^2)=zw\}.$$
For  $\sigma_t \in \Gamma$, the colon $(\sigma_t:x^2y^2)$ is one of the following :
\begin{align*}
&(x^3z:x^2y^2)=xz, && (x^2yz:x^2y^2)=z, && (x^2z^2:x^2y^2)=z^2,\\
&(x^2zw:x^2y^2)=zw, && (x^3y:x^2y^2)=x, && (x^2yw:x^2y^2)=w,\\
&(x^3w:x^2y^2)=xw, && (y^2zw:x^2y^2)=zw. &&
\end{align*}
Hence, $(x^2yz:x^2y^2)=z$ and $(x^2yw:x^2y^2)=w$ are the only linear colons dividing $(y^2zw:x^2y^2)=zw$. Therefore, we get  $T_1=\{x^2yz,\ x^2yw\}$. 
Next, we find 
\begin{align*}
T_2 &= \{\sigma_t\in\Gamma \mid (\sigma_t:x^2yz) \text{ is linear and it divides } (y^2zw:x^2yz)\}\\
&\quad\cup\{\sigma_t\in\Gamma \mid (\sigma_t:x^2yw) \text{ is linear and it divides } (y^2zw:x^2yw)\}.
\end{align*}
 \textbf{Case 1:} For $\sigma'=x^2yz$, we have $(u_4:x^2yz)=(y^2zw:x^2yz)=yw$.
 For any $\sigma_t \in \Gamma$, we have $(\sigma_t:x^2yz)$ is one of the following :
 \begin{align*}
&(x^3z:x^2yz)=x, && (x^2z^2:x^2yz)=z, && (x^2zw:x^2yz)=w,\\
&(x^3y:x^2yz)=x, && (x^2y^2:x^2yz)=y, && (x^2yw:x^2yz)=w,\\
&(x^3w:x^2yz)=xw, && (y^2zw:x^2yz)=yw. &&
\end{align*}
Hence, $(x^2y^2:x^2yz)=y$ and $(x^2yw:x^2yz)= (x^2yw:x^2yz)=w$ are the only linear colons dividing $(u_4:x^2yz)$, so $x^2y^2,x^2yw,x^2zw \in T_2.$

\noindent \textbf{Case 2:}  For $\sigma'=x^2yw$, we have $(u_4:x^2yw)=(y^2zw:x^2yw)=yz$ and for any $\sigma_t \in \Gamma$, we have $(\sigma_t: x^2yw)$ is one of the following :
\begin{align*}
&(x^3z:x^2yw)=xz, && (x^2yz:x^2yw)=z, && (x^2z^2:x^2yw)=z^2,\\
&(x^2zw:x^2yw)=z, && (x^3y:x^2yw)=x, && (x^2y^2:x^2yw)=y,\\
&(x^3w:x^2yw)=x, && (y^2zw:x^2yw)=yz. &&
\end{align*}
Hence, $(x^2zw:x^2yw)=(x^2yz:x^2yw)=z$ and $(x^2y^2:x^2yw)=y$ are the only linear colons dividing  $(u_4:x^2yw)$, so $x^2yz, x^2y^2$ and $x^2zw$ are in $T_2$.
\noindent Therefore, we get 
\begin{align*}
T_2 &= \{x^2zw,\ x^2y^2,\ x^2yw\}\cup\{x^2yz,\ x^2zw,\ x^2y^2\}\\
&= \{x^2y^2,\ x^2yz,\ x^2yw,\ x^2zw\}.
\end{align*}
Now we find
$$T_3=\bigcup_{\sigma'\in T_2}\{\sigma_t\in\Gamma \mid (\sigma_t:\sigma') \text{ is linear and it divides } (y^2zw:\sigma')\}.$$
The contributions of the elements of $T_2$ are as follows:
\begin{itemize}
\item $\sigma'=x^2y^2$ contributes $\{x^2yz,\ x^2yw\}$, as computed above.
\item $\sigma'=x^2yz$ contributes $\{x^2zw,\ x^2y^2,\ x^2yw\}$, as computed above.
\item $\sigma'=x^2yw$ contributes $\{x^2yz,\ x^2zw,\ x^2y^2\}$, as computed above.
\end{itemize}
It remains to compute the contribution of the new element $x^2zw$.
For $\sigma'=x^2zw$, we have $(u_4:x^2zw)=(y^2zw:x^2zw)=y^2$ and for any $\sigma_t \in \Gamma$, $(\sigma_t:x^2zw)$ is one of the following :
\begin{align*}
&(x^3z:x^2zw)=x, && (x^2yz:x^2zw)=y, && (x^2z^2:x^2zw)=z,\\
&(x^3y:x^2zw)=xy, && (x^2y^2:x^2zw)=y^2, && (x^2yw:x^2zw)=y,\\
&(x^3w:x^2zw)=x, && (y^2zw:x^2zw)=y^2. &&
\end{align*}
Hence, $(x^2yz:x^2zw)=(x^2yw:x^2zw)=y$ are the only linear colons dividing  $(u_4:x^2zw)$, so $x^2yz$ and $x^2yw$ are in $T_3$.
\noindent Therefore, we get 
\begin{align*}
T_3 &= \{x^2yz,\ x^2yw\}\cup\{x^2zw,\ x^2y^2,\ x^2yw\}\cup\{x^2yz,\ x^2zw,\ x^2y^2\}\cup\{x^2yz,\ x^2yw\}\\
&= \{x^2y^2,\ x^2yz,\ x^2yw,\ x^2zw\}=T_2.
\end{align*}
Since $T_{i+1}$ depends only on $T_i$, it follows that $T_i=T_2$ for all $i\geq 2$. Hence, the
nonadmissible fiber is
$$T(x^2y^2)=\bigcup_{i\geq 0}T_i=\{x^2y^2,\ x^2yz,\ x^2yw,\ x^2zw\}.$$
\end{example}
Next, we show that the elements of $T(\sigma)$ are indeed nonadmissible with respect to $(i_0,t)$ under certain assumptions. In the rest of the paper, we assume the following setup.
\begin{setup}\label{conditions}
    Let $I=(u_1,\cdots,u_t)\subseteq S$ be a monomial ideal, where $u_1,\cdots ,u_t$ are its minimal monomial generators written in  degree increasing order, and suppose that the following conditions hold:

    \begin{enumerate}[label=(C\arabic*), ref=(C\arabic*)]
 
   \item \label{c1}  if $\mathrm{deg}(u_i) \leq \mathrm{deg}(u_j)$ then $\gcd((u_i:u_j),u_j)=1 $ and
  \item\label{c2} for distinct monomials $u_i, u_j,u_k$ with  $\mathrm{deg}(u_k)\leq \mathrm{deg}(u_i)= \mathrm{deg}(u_j)$, we have that the monomial $(u_i:u_j)$ does not divide $(u_k:u_j).$
\end{enumerate}
\end{setup}
As earlier, suppose that $(u_1,\ldots,u_{m-1}):u_t$ is nonlinear for some $2\leq m\leq t$ and let $(i_0,t)$ be the corresponding pnc index pair.  
Let $\sigma$ be a nonadmissible element with respect to  $(i_0,t)$.   We write $\alpha_j = \mathrm{deg}(u_t)-\mathrm{deg}(u_j)$ for all $j$. With the above setup, we have the following result.  \begin{lemma}\label{admissible 1}
Suppose that $\mathrm{deg}(u_i)= \mathrm{deg}(u_t)$ for all $m\leq i \leq t-1$. Then
every element of $T(\sigma)$  is a nonadmissible element with respect to $(i_0,t)$.
\end{lemma}

Note that the ideal in Example \ref{example admissible2} satisfies all the conditions of Setup \ref{conditions} together with the additional hypotheses of Lemma \ref{admissible 1}. Before proving the above lemma, we gather two crucial steps for the proof 
as Claims \ref{claim-9} and \ref{Claim 6(a)}, in which the hypotheses of Lemma \ref{admissible 1} remain in force. 


 \begin{claim}\label{claim-9}
Let $w\in  \mathfrak{m}^{\alpha_{s'}} u_{s'}$ be a monomial with $1\leq s' \leq t-1$. If the monomial
$(w:u_t)$ is a linear form, then $(w:u_t)$ does not divide $(\sigma :u_t)$. 
\end{claim}
\begin{proof}
Since $\sigma$ is a  nonadmissible element, we can write $\sigma= Mu_s$ where $s \in A(i_0,t)$ and $M$ is a monomial with $\mathrm{supp}(M) \subseteq \mathrm{supp}(u_t)$. Consider 
\begin{eqnarray*}
    (\sigma:u_t)= (Mu_s:u_t)&=& \frac{Mu_s}{\gcd( Mu_s,u_t)}\\ &=& \frac{Mu_s}{\gcd(u_s,u_t) \gcd(M, (u_t:u_s))} ~~~\text{(using Proposition \ref{gcd})} \\ &=& \frac{M (u_s:u_t)}{\gcd(M, (u_t:u_s))} \\ &=& M^{\prime}(u_s:u_t) \\ &=& M^{\prime}(u_{i_0}:u_t)
 \end{eqnarray*}
 We have $M^{\prime}= \frac{M}{\gcd(M, (u_t:u_s))}$. Clearly $\mathrm{supp}(M^{\prime}) \subseteq \mathrm{supp}(M) \subseteq \mathrm{supp}(u_t). $
  Since $(w:u_t)$ is linear,  Lemma \ref{new-1}~\ref{sfm 1} gives $(w:u_t)=(u_{s'}:u_t)$. 
By $\ref{c1}$, we have $\gcd(u_t, (u_{s'}:u_t))=1$ and since  $\mathrm{supp}(M^{\prime}) \subseteq \mathrm{supp}(M) \subseteq \mathrm{supp}(u_t)$, the monomial $(u_{s'}:u_t)$ does not divide $M^{\prime}$. Since $(u_{i_0}:u_t)$ is a part of the minimal generating set of $(u_1,\cdots,u_{m-1}):u_t$, 
so we have the variable $(u_{s'}:u_t)$ does not divide $(u_{i_0}:u_t)$ for $1  \leq s' \leq m-1$ and  for $m \leq s' \leq t-1$, the same holds by $\ref{c2}$. Thus, for every $1 \leq s' \leq t-1$, the variable $(u_{s'}:u_t)$  divides neither $(u_{i_0}:u_t)$ nor $M^{\prime}$ and hence $(u_{s'}:u_t)$ does not divide $(\sigma:u_t)$. 
\end{proof}

\begin{claim}\label{Claim 6(a)}
 Let $w \in \mathfrak{m}^{\alpha_{s'}} u_{s'}$ be a monomial with  $1 \leq s' \leq t-1$ and $s' \notin A(i_0,t)$. Let $\eta = M u_s$ be a monomial with $s \in A(i_0,t)$ and  $\mathrm{supp}(M) \subseteq \mathrm{supp}(u_t)$.  Then $(w: \eta)$ does not divide $(u_t: \eta)$.
\end{claim}
\begin{proof}
Since $s' \notin A(i_0,t)$, either $s' < i_0$, or $s' > i_0$ with
$(u_{s'} : u_t) \neq (u_{i_0} : u_t)$. In both cases
$(u_{s'} : u_t) \neq (u_{i_0} : u_t) = (u_s : u_t)$.
We claim that there is a variable $x_l$ with
\[
  e_{(u_{s'} : u_t)}(x_l) > e_{(u_s : u_t)}(x_l).
\]
Otherwise, if $e_{(u_{s'}:u_t)}(x_l) \leq e_{(u_{s}:u_t)}(x_l)$ for all $x_l \in supp(u_{s'}:u_t)$ then $(u_{s'}:u_t)$ divides $(u_s:u_t)$ which contradicts the definition of a pnc index pair for $1 \leq s' \leq m-1$ and contradicts $\ref{c2}$ for $ m \leq s' \leq t-1$.
Let\[e_{u_s}(x_l)=r_1,\qquad e_{u_{t}}(x_l)=r_2,\qquad e_{u_{s'}}(x_l)=r_3.
\]
It follows from $\ref{c1}$ that
\[
\gcd\big((u_{s'}:u_{t}),\,u_{t}\big)=1.
\]
Therefore $x_l \notin \mathrm{supp}(u_{t})$ that is, $r_2 =0$ and consequently, $x_l \notin \mathrm{supp}(u_{t}:\eta)$. Moreover, since $x_l \notin \mathrm{supp}(M)$, we have $e_{\eta}(x_l)=r_1$.
Thus, $e_{(w:\eta)}(x_l)\geq  r_3-r_1>0$ because $e_{(u_{s'}:u_{t})}(x_l) > e_{(u_s:u_{t})}(x_l)$. Hence, $x_l \in \mathrm{supp}(w:\eta)\setminus \mathrm{supp}(u_t:\eta).$  
\end{proof}
\begin{proof}[Proof of Lemma \ref{admissible 1}]
Since $\Gamma$ is the minimal generating set of $I_{\langle \mathrm{deg}(u_t) \rangle}$, every  $w \in \Gamma$ satisfies $\mathrm{deg}(w)= \mathrm{deg}(u_t)$. In particular, all the elements of $T(\sigma)$ have the same degree as $\mathrm{deg}(u_t)$. We will prove  by using induction on $i$ that every element of $T(\sigma)$ is of the form $Mu_s$ where $s \in A(i_0,t)$ and $\mathrm{supp}(M) \subseteq \mathrm{supp}(u_t).$
For $i=0$, $T_0= \{\sigma\} $, and $\sigma$  is of the required form by definition. Now assume that all elements of $T_i$ are of the form $Mu_s$ with $s \in A(i_0,t)$ and $\mathrm{supp}(M) \subseteq \mathrm{supp}(u_t)$. Let $w \in T_{i+1}$. Then there exists  $\sigma' \in T_i$ such that $(w:\sigma')$ is linear and  divides $(u_t:\sigma')$. By the induction hypothesis, we have $\sigma' = K u_s$ where $s\in A(i_0,t)$ and $\mathrm{supp}(K) \subseteq \mathrm{supp}(u_t)$. Then by Claim \ref{Claim 6(a)}, we have that $w \in \mathfrak{m}^{\alpha_{s'}} u_{s'}$ with $s' \in A(i_0,t)$. Let $w = P u_{s'}$. Now we show that $\mathrm{supp}(P) \subseteq \mathrm{supp}(u_t)$. Since $(w:\sigma')$ is linear and it divides $(u_t:\sigma')$, we can write $$w = \frac{(w:\sigma') \sigma'}{(\sigma':w )} = \frac{(w:\sigma') Ku_s}{(\sigma':w)}= Pu_{s'}.$$
This can be further written as 
$$ w = \frac{(w: \sigma')K \gcd(u_s,u_{s'}) (u_s:u_{s'})} {(\sigma':w)} = P \gcd(u_{s'},u_s) (u_{s'}:u_s)$$
which gives $$ \frac{(w: \sigma')K (u_s:u_{s'})} {(\sigma':w)} = P  (u_{s'}:u_s).$$
So, we have $\mathrm{supp}(P) \subseteq \mathrm{supp}(w:\sigma')\cup \mathrm{supp}(K)\cup \mathrm{supp}(u_s:u_{s'})\subseteq \mathrm{supp}(u_t) \cup \mathrm{supp}(u_s:u_{s'}) \subseteq \mathrm{supp}(u_t)$, where the last containment follows from the fact that $(u_s:u_t)=(u_{s'}:u_t)=(u_{i_0}:u_t)$.
Therefore we have $\mathrm{supp}(P) \subseteq \mathrm{supp}(u_t)$.
\end{proof}
We end this section by noting that $(u_t:\sigma')$ is nonlinear for all $\sigma'\in T(\sigma).$ This follows from Lemma \ref{admissible 1} and Remark \ref{Claim 5-new}. 
\section{When do componentwise linear quotients imply linear quotients?}\label{mainresults}
In this section, we prove the main result of the paper, Theorem \ref{Theorem 4.7}. The proof goes by induction on the number of distinct degrees of the monomial generators of the ideal. The base case is established in Theorem \ref{Theorem 4.6}  where we assume that the ideal is generated by monomials of two distinct degrees. We obtain Corollary \ref{cor 5.8} as a notable consequence of the main results.  We also recover  \cite[Theorem 4.3]{mittal2026squarefree} in Corollary \ref{cor 5.9}. 
\begin{theorem}\label{Theorem 4.6}
Let $I \subseteq S$ be a  monomial ideal minimally generated by the monomials $$\{u_1,\cdots,u_r, u_{r+1},\cdots,u_{r+s}\}$$
      where $\mathrm{deg}(u_i)= d$ for  $ 1 \leq i \leq r$ and $\mathrm{deg}(u_j)= d+e$, for $r+1 \leq j \leq r+s$, for some integer $e>0$. Suppose  that 
      the conditions $\ref{c1}$ and $\ref{c2}$, as in Setup \ref{conditions}, hold for the monomials $u_1,\ldots,u_{r+s}.$ If $I$ has componentwise linear quotients then $I$ has linear quotients. \end{theorem}
\begin{proof}
   Since $I$ has componentwise linear quotients, 
  $I_{\langle d\rangle}= (u_1,u_2,\ldots,u_r)$ has linear quotients. By Fact \ref{fact 2.1}~ \ref{fact-3}, there exists an admissible order of the generators $u_1,\ldots,u_r$ of $I_{\langle d \rangle}$. By relabeling generators, if needed, we may assume that $(u_1,u_2,\ldots,u_r)$ is an admissible order.
  
  Suppose, if possible,  $I$ does not have linear quotients then there exists a largest integer $t \geq 1$ such that $$(u_1, \cdots ,u_r,u_{r+i_1},u_{r+i_2}, \cdots, u_{r+i_{t-1}})$$ has linear quotients for some choice of distinct indices $i_1,i_2,\cdots,i_{t-1} \in \{1,\cdots,s\}$. Observe that $t \leq s$. Now we pick one such  choice of $i_1,\cdots,i_{t-1}$ and relabel the generators (for  ease of notation) as $u_{r+1},u_{r+2}, \cdots,u_{r+t-1}$, respectively and the rest as $u_{r+t},\cdots ,u_{r+s}$ in any order. Thus, $(u_1,u_2,\cdots,u_r,u_{r+1},
   \cdots,u_{r+t-1})$ has linear quotients, and $(u_1,u_2, \cdots,u_r,u_{r+1},u_{r+2},\cdots,u_{r+t-1}):u_{r+j}$ is nonlinear for every $t \leq j \leq s$.
    
    
 Now we consider the ideal $$I_{\langle{d+e}\rangle}= \mathfrak{m}^e I_{\langle d \rangle} + \left( u_{r+1}, \cdots, u_{r+s}\right).$$ Since $I$ has componentwise linear quotients, $I_{\langle{d+e}\rangle}$ has linear quotients and hence admits an admissible order. However, we will show that $I_{\langle{d+e}\rangle}$ does not admit an admissible order which is a contradiction. For that purpose, let $\Gamma$ be the minimal monomial generating set of $I_{\langle d+e \rangle}$ and let $\sigma_{\bullet}: \sigma_1,\cdots,\sigma_{\mu(\Gamma)}$ be an arbitrary order of $\Gamma$. By this, we mean that $\Gamma=\{\sigma_1,\cdots,\sigma_{\mu(\Gamma)}\}.$ Note that $ u_{r+i}\in \Gamma$ for all $1 \leq i \leq s$ and $G(\mathfrak{m}^e u_j)\cap \Gamma \neq \emptyset$ for all $1\leq j\leq r $. Suppose that $u_{r+s}= \sigma_a$ for some $a\geq1$ in $\sigma_{\bullet}$.  We now argue that 
$\sigma_{\bullet}$ is not an admissible order. 

Let $\alpha_i = \mathrm{deg}(u_{r+s})-\mathrm{deg}(u_i)$ for $i \neq r+s$. Clearly, $\alpha_{i}= e$ or $0$ for all $i$. Since $(u_1,u_2, \cdots , u_{r+t-1}):u_{r+s}$ is nonlinear,   there exists a pnc index pair $(i_0, r+s)$ and we have the primitive nonlinear fiber $A(i_0,r+s)$ with respect to $(i_0, r+s)$. Note that the nonadmissible elements with respect to  $(i_0, r+s)$ are present in $\Gamma$, since they are monomials of degree $d+e$ in $I$. We may assume that all of them  appears after $u_{r+s}$ in the ordering $\sigma_{\bullet}$. Otherwise, if there exists a nonadmissible element, say $\sigma_k$, appearing  before $u_{r+s}$, then in the colon ideal $(\sigma_1,\cdots,\sigma_{k},\cdots,\sigma_{a-1}):u_{r+s}$, the monomial $(\sigma_k:u_{r+s})$ is nonlinear and is not divisible by any linear generators of this ideal follows from Claim \ref{claim-9}. Hence, the colon ideal $(\sigma_1,\cdots,\sigma_{k},\cdots,\sigma_{a-1}):u_{r+s}$ is nonlinear. Therefore, $\sigma_{\bullet}$ is not an admissible order and we are done. 

 We now choose a variable $x_{l} \in \mathrm{supp}(u_{r+s})$ and define $$\sigma = x_{l}^{\alpha_{i_0}} u_{i_0}.$$
Clearly $\sigma$ is a nonadmissible element with respect to $(i_0, r+s)$.  Now we consider the nonadmissible fiber $T(\sigma)$. By  Lemma \ref{admissible 1}, every element of $T(\sigma)$ is a  nonadmissible element with respect to $(i_0,r+s)$ and hence they appears after $u_{r+s}$ in the order $\sigma_{\bullet}$. 

We choose the smallest index $k_0$
in the given ordering $\sigma_{\bullet}$ such that $\sigma_{k_0} \in T(\sigma)$. Let $\sigma_{k_0} \in T_{l}$ for some $l \geq 0$. By Lemma \ref{admissible 1}, $\sigma_{k_0}$  is a  nonadmissible element and  by Remark \ref{Claim 5-new}, we have $(u_{r+s}:\sigma_{k_0})$ is nonlinear.
Consider the colon ideal $$(\sigma_1,\cdots,u_{r+s},\cdots,\sigma_{{k_0}-1}):\sigma_{k_0}.$$
Suppose, if possible, the above colon ideal is linear, then there exists some $\sigma_p$ with $p<k_0$ such that $(\sigma_p : \sigma_{k_0})$ is linear and it divides $(u_{r+s}:\sigma_{k_0})$. This implies $\sigma_p \in T_{l +1 }\subseteq T(\sigma)$ which is a contradiction for the choice of the index $k_0$. Therefore, the above colon ideal is nonlinear. Hence, we conclude that
    $\sigma_{\bullet}: \sigma_1,\ldots,\sigma_{\mu(\Gamma)}$ is not an admissible order. 
 \end{proof}
\begin{theorem}\label{Theorem 4.7}
 Let $I\subseteq S$ be a monomial ideal. Suppose the unique minimal monomial generators of $I$ satisfy
      the conditions $\ref{c1}$ and $\ref{c2}$, as in  Setup \ref{conditions}. If $I$ has componentwise linear quotients then $I$ has linear quotients. 
    
\end{theorem}
\begin{proof}

Let $0<d_0<d_1<\cdots<d_m$ be the distinct degrees of the elements of $G(I)$.
We arrange the elements of $G(I)$ in degree increasing order and write  $$ G(I)=\{u_1,\ldots,u_{r_0},u_{r_{0}+1},\ldots,u_{r_1}, u_{r_1+1}, \ldots ,u_{r_{m-1}+1} , \ldots ,u_{r_m}\}$$ where $r_j>0$ for $0\leq j\leq m$ and 
\begin{gather*}
\mathrm{deg}(u_1)=\mathrm{deg}(u_2)=\cdots=\mathrm{deg}(u_{r_0})=d_0,\\
\mathrm{deg}(u_{r_0+1})=\mathrm{deg}(u_{r_0+2})=\cdots=\mathrm{deg}(u_{r_1})=d_1,\\
\vdots\\
\mathrm{deg}(u_{r_{m-1}+1})=\mathrm{deg}(u_{r_{m-1}+2})=\cdots=\mathrm{deg}(u_{r_m})=d_m .
\end{gather*}


We prove the theorem by induction on $m$. Suppose $m=0$. Then the ideal $I= (u_1,\cdots,u_{r_0})= I_{\langle d_0 \rangle}$. Since $I$ has componentwise linear quotients, $I_{\langle d_0 \rangle}= I$ has linear quotients and we are done.

Now for $m=1$, $I=(u_1,\dots,u_{r_1})$, where $\mathrm{deg}(u_j)=d_0$ for $1\leq j\leq r_0$ and $\mathrm{deg}(u_j)=d_1$ for $r_0<j\leq r_1$ and by assumption, both the conditions $\ref{c1}$ and $\ref{c2}$  hold for all minimal monomial generators of $I$. Then the  result for $m=1$ follows from Theorem \ref{Theorem 4.6}. 

 Now suppose that $m \geq 2$  and assume that the result holds for ideals whose minimal monomial generators lie in $m$ distinct degrees. Set
\[
I'=(u_1,\dots,u_{r_{m-1}}), \qquad\text{so that}\qquad I=I'+(u_{r_{m-1}+1},\dots,u_{r_m}).
\]
Since $I'_{\langle j\rangle}=I_{\langle j\rangle}$ for all $j\leq d_{m-1}$ and $I$ has componentwise linear quotients, it follows that $I'_{\langle j\rangle}$ has linear quotients for all $j\leq d_{m-1}$. Further, for $j>d_{m-1}$, we have $I'_{\langle j \rangle} =\mathfrak{m}I'_{\langle j-1 \rangle}.$ Since $I'_{\langle d_{m-1}\rangle}$ has linear quotients, applying  Fact \ref{fact 2.1}~\ref{fact-3}, we get that $I'_{\langle j \rangle}$ has linear quotients for $j=d_{m-1}+1.$ Similarly by repeated application of Fact \ref{fact 2.1}~\ref{fact-3}, we obtain that $I'_{\langle j \rangle}$ has linear quotients for all $j\geq d_{m-1}+1.$ Therefore $I'$ has componentwise linear quotients and  $I'$ satisfies conditions  $\ref{c1}$ and $\ref{c2}$. By induction hypothesis, $I'$ has linear quotients and by Fact \ref{fact 2.1}~\ref{fact-3}, there exists a degree increasing admissible order of $G(I')$. After relabelling the generators, if needed, we may assume that this order is $u_1,\dots,u_{r_{m-1}}$. Thus $(u_1,\dots,u_{p-1}):u_p$ is generated by variables for all $2\leq p\leq r_{m-1}$.

Now, suppose if possible, $I$ does not have linear quotients. Then there exists a largest integer $t\geq 1$ such that
\[
(u_1,\ldots,u_{r_{m-1}},\ u_{r_{m-1}+i_1},\ldots,u_{r_{m-1}+i_{t-1}})
\]
has linear quotients for some choice of $1\leq i_1,\dots,i_{t-1}<r_m-r_{m-1}$. Observe that $t\leq r_m-r_{m-1}$. We fix one such choice and relabel (if needed) the corresponding generators as $u_{r_{m-1}+1},\dots,u_{r_{m-1}+t-1}$, and the remaining ones as $u_{r_{m-1}+t},\dots,u_{r_m}$ in any order. With these notations, we have $(u_1,\dots,u_{r_{m-1}+t-1})$ has linear quotients and the colon ideal  $(u_1,\dots,u_{r_{m-1}+t-1}):u_{r_{m-1}+j}~ \text{is nonlinear}$  for every $t \leq j\leq r_m-r_{m-1}.$

For $1\leq i\leq r_{m-1}$, let $\alpha_i=d_m-\mathrm{deg}(u_i)$. Now consider the ideal
\[
I_{\langle d_m\rangle}=\mathfrak{m}^{d_m-d_{m-1}}I_{\langle d_{m-1}\rangle}+(u_{r_{m-1}+1},\dots,u_{r_m}).
\]
Since $I$ has componentwise linear quotients, $I_{\langle d_m\rangle}$ has linear quotients and hence admits an admissible order. However, we now show that $I_{\langle d_m\rangle}$ does not admit an admissible order, which is a contradiction. For this purpose, let $\Gamma$ be the minimal monomial generating set of $I_{\langle d_m\rangle}$, and let $\sigma_{\bullet}:\sigma_1,\dots,\sigma_{\mu(\Gamma)}$ be an arbitrary order of $\Gamma$, that is, $\Gamma=\{\sigma_1,\dots,\sigma_{\mu(\Gamma)}\}$. Note that $u_{r_{m-1}+j}\in\Gamma$ for all $1\leq j\leq r_m-r_{m-1}$, and $G(\mathfrak{m}^{\alpha_i}u_i)\cap\Gamma\neq\emptyset$ for all $1\leq i\leq r_{m-1}$. Assume that $u_{r_m}= \sigma_a$ in $\sigma_{\bullet}$ for some $a \geq 1$. We show that $\sigma_{\bullet}$ is not an admissible order.

 Since $(u_1,\dots,u_{r_{m-1}+t-1}):u_{r_m}$ is nonlinear, there exists a pnc index pair $(i_0,r_m)$ and we have the primitive nonlinear fiber $A(i_0,r_m)$. Note that the nonadmissible elements with respect to  $(i_0, {r_m})$ are present in $\Gamma$ as they are monomials in $I$ with degree $d_m$. We may assume that they  appear after $u_{r_m}$ in the ordering $\sigma_{\bullet}$. Otherwise, if there exists a nonadmissible element, say $\sigma_k$, appearing  before $u_{r_m}$, then in the colon ideal $(\sigma_1,\cdots,\sigma_{k},\cdots,\sigma_{a-1}):u_{r_m}$, the monomial $(\sigma_k:u_{r_m})$ is nonlinear and it is not divisible by any linear generator of $(\sigma_1,\cdots,\sigma_{k},\cdots,\sigma_{a-1}):u_{r_m}$ follows from Claim \ref{claim-9}  which means that the colon ideal $(\sigma_1,\cdots,\sigma_{k},\cdots,\sigma_{a-1}):u_{r_m}$ is nonlinear. Therefore, $\sigma_{\bullet}$ is not an admissible order and we are done.

We now choose a variable $x_l\in\operatorname{supp}(u_{r_m})$ and set $\sigma=x_l^{\alpha_{i_0}}u_{i_0}$. Clearly, $\sigma$ is a nonadmissible element with respect to $(i_0,r_m)$. Now we consider the nonadmissible fiber $T(\sigma)$. By Lemma \ref{admissible 1}, every element of $T(\sigma)$ is a  nonadmissible element with respect to  $(i_0,r_m)$ and hence they appear after $u_{r_m}$ in the order $\sigma_{\bullet}$. 

Now we choose the smallest index $k_0$
in the given ordering $\sigma_{\bullet}$ such that $\sigma_{k_0} \in T(\sigma) $. Let $\sigma_{k_0} \in T_{l}$ for some $l \geq 0$. By Lemma \ref{admissible 1}, $\sigma_{k_0}$  is a  nonadmissible element and  by Remark \ref{Claim 5-new}, we have $(u_{r_m}:\sigma_{k_0})$ is nonlinear.
Now consider the colon ideal $$(\sigma_1,\cdots,u_{r_m},\cdots,\sigma_{{k_0}-1}):\sigma_{k_0}.$$
Suppose, if possible, the above colon ideal is linear, then there exists some $\sigma_p$ with $p<k_0$ such that $(\sigma_p : \sigma_{k_0})$ is linear and it divides $(u_{r_m}:\sigma_{k_0})$. This implies $\sigma_p \in T_{l +1 }\subseteq T(\sigma)$ which is a contradiction for the choice of the index $k_0$. Therefore, the above colon ideal is nonlinear. Hence, we conclude that
    $\sigma_{\bullet}: \sigma_1,\ldots,\sigma_{\mu(\Gamma)}$ is not an admissible order.  
\end{proof}
In the rest of this section, 
 we review the conditions $\ref{c1}$
and $\ref{c2}$ and introduce the notions of \emph{compatible exponents} and
\emph{partially dominant ideals} in order to find ideals for which Question \ref{Question} has an affirmative answer. 

\begin{definition}\label{def:CE-PV}
Let $I$ be a monomial ideal with minimal monomial generating set $G(I)$.
\begin{enumerate}
  \item \label{ce}We say that $I$ has \emph{compatible exponents} if for all $u,v\in G(I)$ with
  $u\neq v$ and $\mathrm{deg}(u)\leq\mathrm{deg}(v)$, we have $e_u(x)\leq e_v(x)$ for every
  $x\in\mathrm{supp}\big(\gcd(u,v)\big)$.
 
  \item \label{pdv}A variable $x\in\mathrm{supp}(u)$ is said to be a {\em partially dominant variable of $u$ with respect to $I$} if   $e_u(x)>e_w(x)$ for every $w\in G(I)$ with $w\neq u$ and $\mathrm{deg}(w)\leq\mathrm{deg}(u)$. Furthermore, we say that $I$ is a {\em partially dominant ideal}  if every  $u\in G(I)$ has a partially dominant variable with respect to $I$. 
\end{enumerate}
\end{definition}

These two notions are independent of each other, as demonstrated in the examples below.  

\begin{example}\label{ex:CE-PV}
Let $I=(x_1^2x_2,\;x_1^2x_3,\;x_2x_3x_4^3)\ \subseteq K[x_1,x_2,x_3,x_4]$ be  a monomial ideal. It is easy to see that \(I\) has compatible exponents and \(x_2,x_3\) and \(x_4\) are partially dominant variables of \(x_1^2x_2,x_1^2x_3\) and \(x_2x_3x_4^3\), respectively.

\end{example}
\begin{example}\label{independent notion}
 Let  $I=(x_1^2,\;x_1x_2,\;x_1x_3) \subseteq K[x_1,x_2,x_3]$ be  a monomial ideal. Then \(I\) does not have compatible exponents because
\[
\mathrm{deg}(x_1^2)=\mathrm{deg}(x_1x_2)=2
\quad\text{but}\quad
e_{x_1^2}(x_1)=2\neq 1=e_{x_1x_2}(x_1).
\] 
 However, $x_1,$ $x_2$ and $x_3$ are partially dominant variables of $x_1^2, x_1x_2$ and $x_1x_3$, respectively. 
\end{example}
See Example \ref{ex:sharp} for an ideal $I$ that has compatible exponents, but it has a minimal monomial generator without a partially dominant variable. 
We now show that the two conditions of Definition~\ref{def:CE-PV} imply~$\ref{c1}$
and~$\ref{c2}$, respectively.

\begin{lemma}\label{compatibe}
Let $I$ be a monomial ideal.
\begin{enumerate}
  \item\label{part1} $I$ has compatible exponents if and only if $G(I)$ satisfies~$\ref{c1}$. In
  particular, every squarefree monomial ideal satisfies~$\ref{c1}$.
  \item\label{part2} If $I$ is a partially dominant ideal, then $G(I)$
  satisfies~$\ref{c2}$.
\end{enumerate}
\end{lemma}
\begin{proof}
\begin{enumerate}
\item $I$ has compatible exponents if and only if for all $u_i, u_j \in G(I)$
with $\mathrm{deg}(u_i) \le \mathrm{deg}(u_j)$ and for all
$x \in \mathrm{supp}(\gcd(u_i,u_j))$, we have $e_{u_i}(x) \le e_{u_j}(x)$,
that is, $e_{\gcd(u_i,u_j)}(x) = e_{u_i}(x)$. This is equivalent to
$e_{(u_i:u_j)}(x) = e_{u_i}(x) - e_{\gcd(u_i,u_j)}(x) = 0$, that is,
$\gcd\bigl(\gcd(u_i,u_j),(u_i:u_j)\bigr) = 1$. 
Since $\mathrm{supp}\bigl(\gcd((u_i:u_j),u_j)\bigr) \subseteq
\mathrm{supp}(\gcd(u_i,u_j))$, we have
$\gcd\bigl(\gcd(u_i,u_j),(u_i:u_j)\bigr)=1$ if and only if
$\gcd\bigl((u_i:u_j),u_j\bigr)=1$. Hence $I$ has compatible exponents if and
only if $G(I)$ satisfies $\ref{c1}$.

In particular, if $I$ is squarefree, then $e_{u}(x)=1$ for all $x\in \mathrm{supp}(u)$ and for all $u\in G(I)$ which implies that $I$ has compatible exponents. 
\item \label{partially} Let $u_i,u_j,u_k\in G(I)$ be the distinct generators  with $\mathrm{deg}(u_k)\leq \mathrm{deg}(u_i)= \mathrm{deg}(u_j) $, as in~$\ref{c2}$ and let $x$ be a partially dominant variable of
$u_i$. We write $a=e_{u_i}(x)$, $b=e_{u_j}(x)$, and $c=e_{u_k}(x)$. Since $u_j,u_k$ are
different from $u_i$ and have degree at most $\mathrm{deg}(u_i)$, we get $b<a$ and $c<a$.
Therefore, $e_{(u_k:u_j)}(x)=\max\{c-b,\,0\}<a-b=e_{(u_i:u_j)}(x),$
so $(u_i:u_j)\nmid(u_k:u_j)$.\qedhere
\end{enumerate}\end{proof}
The converse of Lemma \ref{compatibe}~\eqref{part2} does not hold, as the following example shows. 
\begin{example}\label{ex:sharp}
Let $I=(x_1x_2x_3,\,x_1x_4x_5,\,x_2x_6x_7,\,x_3x_8x_9)\subseteq K[x_1,\dots,x_9]$ be a monomial ideal with
generators of degree $3$. It is easy to see that $x_1x_2x_3$ has no partially dominant variable. We now show that $G(I)$ satisfies $\ref{c2}$. Let $u_i,u_j,u_k\in G(I)$ be the distinct generators. As the generators are
squarefree, $(u_i:u_j)$ is the product of the variables dividing $u_i$ but not $u_j$, and
similarly for $(u_k:u_j)$. Hence it suffices to find a variable $x$ dividing $u_i$ but
 divides neither $u_j$ nor $u_k$. Such an $x$ divides $(u_i:u_j)$ but not $(u_k:u_j)$, implying
 $(u_i:u_j)\nmid(u_k:u_j)$. The same $x$ works for arguing that  $(u_i:u_k)\nmid (u_j:u_k)$. So, one can swap $u_j$ and $u_k$ in the following explanation:  for $u_i=x_1x_2x_3$, if $u_j=x_1x_4x_5$ and $u_k=x_2x_6x_7,$ then $x=x_3;$ if $u_j=x_1x_4x_5$ and $u_k=x_3x_8x_9,$ then $x=x_2;$ if $u_j=x_2x_6x_7$ and $u_k=x_3x_8x_9,$ then $x=x_1$. For $u_i = x_1x_4x_5$,
$x_2x_6x_7$ or $x_3x_8x_9$, choose $x=x_4$, $x_6$ or $x_8$, respectively. In all cases, the monomials of $G(I)$ satisfy $\ref{c2}$.
\end{example}

Combining Lemma~\ref{compatibe} with Theorem~\ref{Theorem 4.7}, we obtain the
following classes of ideals for which the notions of componentwise linear quotients and linear quotients coincide.
\begin{corollary}\label{cor 5.8}
Let $I$ be a monomial ideal with compatible exponents, and assume that 
\begin{enumerate}
  \item \label{cp1} the minimal generators of $I$ have pairwise distinct degrees, or
  \item \label{cp2} $I$ is partially dominant.
\end{enumerate}
Then $I$ has componentwise linear quotients if and only if $I$ has linear quotients.
\end{corollary}
\begin{proof}
By Lemma~\ref{compatibe} \eqref{part1}, $G(I)$ satisfies~$\ref{c1}$. In case \eqref{cp1}, $\ref{c2}$ holds
trivially since no two generators have the same degree, and in case \eqref{cp2}, it holds by
Lemma \ref{compatibe} \eqref{part2}. The result now follows from Theorem~\ref{Theorem 4.7} and Fact \ref{fact 2.1} ~\ref{lq clq}.
\end{proof}
As an easy consequence, we recover \cite[Theorem 4.3]{mittal2026squarefree}.
\begin{corollary}\label{cor 5.9} \cite[Theorem 4.3]{mittal2026squarefree}
  Let $I$ be a squarefree monomial ideal minimally generated by monomials of distinct degrees.   
 Then $I$ has componentwise linear quotients if and only if $I$ has linear quotients.
\end{corollary}
\begin{proof}
By Lemma~\ref{compatibe} \eqref{part1},  $I$, being a squarefree monomial ideal, has compatible exponents. The result follows from Corollary \ref{cor 5.8} \eqref{cp1}.
\end{proof}
 
We now turn to the classes of ideals mentioned in  Introduction. Recall that a variable $x \in \mathrm{supp}(u)$
is a \emph{dominant variable} of $u \in G(I)$ if $e_u(x) > e_w(x)$ for every
$w \in G(I)$ with $w \neq u$, and that $I$ is a \emph{dominant ideal} if every
$u \in G(I)$ has a dominant variable \cite[Definition 2.1]{Alesandroni2014MinimalRO}. Dominant ideals, as in \cite{Alesandroni2014MinimalRO}, are subclass of partially dominant ideals.  A squarefree monomial ideal $I$ can be realized as the facet ideal of a simplicial complex, say $\Delta_I$. Recall that a vertex of a simplicial complex $\Delta$ is \emph{free} if it belongs to
exactly one facet of $\Delta$  see \cite[Definition 3.2]{faridi2005cohen} and now we introduce the following weaker notion. Let $F$ be a facet of $\Delta$. A vertex $v\in F$ is called a \emph{partially free
vertex} of $F$ if $v\notin G$ for every facet $G\neq F$ of $\Delta$ with
$|G|\le|F|$. A free vertex of $F$ is partially free, and the two notions coincide when
$\Delta$ is pure. It follows from the next remark that a squarefree monomial ideal $I$ has linear quotients if and only if it has componentwise linear quotients provided that every facet of the corresponding simplicial complex $\Delta_I$ has a  partially free vertex.  
\begin{remark}\label{dooomy}
  A squarefree monomial ideal $I$ is dominant (respectively, partially dominant) if and only if every facet of $\Delta_I$ has a free vertex (respectively, a partially free vertex). 
\end{remark} 
\begin{proof}\leavevmode
    Let $F$ be a facet of $\Delta_{I}$. 
 Since
$x_F$ is squarefree, for every vertex $v$, we have
\[
e_{x_F}(x_v)=
\begin{cases}
1, & v\in F,\\
0, & v\notin F.
\end{cases}
\]   
 Hence,
\begin{align*}
x_v \text{ is a dominant variable of } x_F
&\iff e_{x_F}(x_v)>e_{x_G}(x_v) \text{ for all facets } G\neq F\\
&\iff v\in F \text{ and } v\notin G \text{ for all facets } G\neq F\\
&\iff v \text{ is a free vertex of } F.
\end{align*}
As $F$ is arbitrary, every generator of $I$ has a dominant variable if and
only if every facet of $\Delta_I$ has a free vertex. The partially dominant case follows in the same way, restricting to facets $G$ with $|G| \leq |F|$.
\end{proof}
Recall that $2$-dominant monomial ideals are defined in \cite[Definition~1.2]{welte2026minimal} as the monomial ideals in which no minimal generator divides the least common multiple of two other minimal generators. Clearly, $2$-dominant ideals  satisfy $\ref{c2}$ since $(u_i : u_j)$ divides $(u_k : u_j)$ implies $u_i$ divides $ \mathrm{lcm}(u_j, u_k)$. 
\begin{remark}\label{rem:relations}
Let $I\subseteq S$ be a monomial ideal with at least three minimal generators. Then $I$ is dominant if and only if no element of $G(I)$ divides the least
common multiple of all the other elements of $G(I)$, see
\cite[p.~6]{welte2026minimal}. Hence every dominant ideal is
$2$-dominant. Also, every dominant ideal is partially dominant, and the two notions
coincide when $I$ is generated in a single degree. We now show that no other
implication holds between dominant, partially dominant and $2$-dominant ideals.
\begin{enumerate}\label{dom}
  \item \label{pd} Let  $I=(xy,\ xzs,\ ywt)$ be a monomial ideal in $K[x,y,z,s,w,t]$. Then $I$ is partially
dominant, since $x$, $z$ and $w$ are partially dominant variables of $xy$,
$xzs$ and $ywt$, respectively. However, $xy \mid
\operatorname{lcm}(xzs,ywt)$. Hence $I$ is neither $2$-dominant nor dominant.

  \item \label{twodom} Let 
        $I=(xyz,\ xu,\ yv,\ zw)
        $ be a monomial ideal in $K[x,y,z,u,v,w]$, as in \cite[Example 1.3]{welte2026minimal}. Observe that
        $xyz$ does not divide the lcm of any pair of the generators
        $xu,yv,zw$, and each of $xu,yv,zw$ contains a variable which divides no other
        generator. Therefore, $I$ is $2$-dominant. However, $xyz$ divides
        $\operatorname{lcm}(xu,yv,zw)$ and  has no partially dominant variable, so $I$ is neither dominant nor partially dominant.
\end{enumerate}
\end{remark}

The class of ideals satisfying $\ref{c2}$ contains the dominant, partially
dominant and $2$-dominant ideals, and the following example shows that it is
strictly bigger than the union of these three classes.
\begin{example}\label{bigger class c2}
Let $I=(xy, zw, st, xzs, yabc) \subseteq K[x,y,z,w,s,t,a,b,c]$ be a monomial ideal. Since $xy$ divides $\operatorname{lcm}(xzs,yabc)$, the ideal $I$ is not $2$-dominant. It is easy to see that $xzs$ does not have  a partially dominant variable  and therefore $I$ is not partially dominant. The only generators of $I$ of the same degree are $xy$, $zw$ and $st$, and
these have pairwise disjoint supports. Thus $(xy:zw)=xy$ does not divide
$(st:zw)=st$, and the same holds for every other choice of three distinct
monomials among them. Hence $I$ satisfies $\ref{c2}$, but $I$ is neither  partially dominant, nor $2$-dominant.
\end{example}
 We now give a combinatorial interpretation of $2$-dominant ideals.
Following \cite{erdHos1985families}, a family of sets $\mathcal{F}$ is called an    \emph{$r$-cover-free} family if
$
  F_{0} \not\subseteq F_{1} \cup \dots \cup F_{r}
$
holds for all $F_{0}, F_{1}, \dots, F_{r} \in \mathcal{F}$ with
$F_{i} \neq F_{j}$ whenever $i \neq j$.
In particular, $\mathcal{F}$ is \emph{$2$-cover-free} if
$F_0 \not\subseteq F_1\cup F_2$ for all pairwise distinct $F_0, F_1, F_2 \in \mathcal{F}$. Such families were first studied in \cite{erdos1982families}. 
For a squarefree monomial ideal $I$, the supports of its minimal generators
form a family of sets, and $I$ is $2$-dominant if and only if this family is
$2$-cover-free. Therefore,  squarefree $2$-dominant ideals equivalently, the squarefree monomial ideals corresponding to $2$-cover-free families satisfy  $\ref{c1}$ and $\ref{c2}$ and hence they have componentwise linear quotients if and only if they have linear quotients.
\begin{example}\label{fano planes}
As an example of a  $2$-cover-free family of sets, we consider the clutter $\mathcal{L}=\{L_1,\dots,L_7\}$ of lines of the Fano plane on the
ground set $\{1,\dots,7\}$,  defined in \cite{abdi2022clean}, and  let
$I=(x_{L_1},\dots,x_{L_7})$ be the edge ideal of $\mathcal{L}$ where
$x_{L_i}=\mathop\prod\limits_{\ell\in L_i}x_\ell$. Since any two lines meet in
exactly one point, no line is contained in the union of two other lines.
Therefore $\mathcal{L}$ is $2$-cover free and  $I$ satisfies $\ref{c2}$. However, $I$ is generated in a single
degree. For such ideals the notions of componentwise linear quotients and linear
quotients coincide. The interesting case arises when weights are attached to the variables.
Let $\mathbf{a}=(a_1,\dots,a_7)$ be a vector of positive integers. Following
\cite{hibi2026componentwise}, we denote by $I^{[\mathbf{a}]}$ the monomial ideal
generated by the monomials that are obtained from the generators of $I$ by
replacing each variable $x_{\ell}$ with $x_{\ell}^{a_{\ell}}$ that is,
\[
  I^{[\mathbf{a}]}=(u_1,\dots,u_7), \qquad
  u_i=\prod_{\ell\in L_i}x_\ell^{a_\ell}.
\]
For a suitable choice of $\mathbf{a}$, the ideal $I^{[\mathbf{a}]}$ is generated in
more than one degree. The ideal $I^{[\mathbf{a}]}$ satisfies $\ref{c1}$ and $\ref{c2}$
for every choice of $\mathbf{a}$. Indeed, for $i\neq j$ we have
\[
  \gcd(u_i,u_j)=\prod_{\ell\in L_i\cap L_j}x_\ell^{a_\ell}
  \qquad\text{and}\qquad
  (u_i:u_j)=\frac{u_i}{\gcd(u_i,u_j)}=\prod_{\ell\in L_i\setminus L_j}x_\ell^{a_\ell}.
\]
Since $(L_i\setminus L_j)\cap L_j=\emptyset$, it follows that
$\gcd((u_i:u_j),\,u_j)=1$, so $\ref{c1}$ holds. Moreover, for pairwise distinct
$i,j,k$ we have
\[
  (u_i:u_j)\mid(u_k:u_j)
  \iff L_i\setminus L_j\subseteq L_k\setminus L_j
  \iff L_i\subseteq L_j\cup L_k .
\]
Since $|L_i|=3$ and $|L_i\cap L_j|=|L_i\cap L_k|=1$, we obtain
$|L_i\cap(L_j\cup L_k)|\le 2<|L_i|$, so $L_i\not\subseteq L_j\cup L_k$ and
$\ref{c2}$ holds. Consequently, by Theorem \ref{Theorem 4.7}, $I^{[\mathbf{a}]}$ belongs to the class of ideals
for which the notions of componentwise linear quotients and linear quotients coincide.
\end{example}

The following example shows that neither condition $\ref{c2}$ nor the partially dominant property is necessary for an ideal to have linear quotients.
\begin{example}\label{lqs}
 Let $I=(x_1x_2,\,x_1x_3,\,x_2x_3)\subseteq K[x_1,x_2,x_3]$ be  a monomial ideal.  We have
\[
(x_1x_2):x_1x_3=(x_2),\qquad (x_1x_2,\,x_1x_3):x_2x_3=(x_1,\,x_1)=(x_1).
\]
Since both the colon ideals are generated by variables, $I$ has linear quotients with  $x_1x_2,\ x_1x_3,\ x_2x_3$ as an admissible order and
therefore componentwise linear quotients by \cite[Theorem ~2.7]{MR2557882}. Now we show that $I$ is not partially dominant. For $u=x_1x_2$, the variable
$x_1$ divides $x_1x_3$ and $x_2$ divides $x_2x_3$, so $u$ has no partially dominant variable. By the
symmetry of $I$ under permutations of $x_1,x_2,x_3$, the same holds for $x_1x_3$ and
$x_2x_3$.  To see that $\ref{c2}$ does not hold, choose $u_i=x_1x_3,$ $u_j=x_1x_2$ and $u_k=x_2x_3.$ Then $(u_i:u_j)=x_3=(u_k:u_j).$
 \end{example}

 We conclude this section by showing that Setup~\ref{conditions} does not hold for the counterexamples constructed in Section~2.
In each of them, the condition $\ref{c2}$ fails. To see this, we exhibit below monomials
$u_i, u_j, u_k$ with $\deg(u_k) \le \deg(u_i) = \deg(u_j)$ such that
$(u_i : u_j)$ divides $(u_k : u_j)$.

\begin{remark}\leavevmode
\begin{enumerate}
\item The monomial ideal $I$ given in Example~\ref{ex:nonsqfree}  satisfies $\ref{c1}$ but does not satisfy $\ref{c2}$.
Indeed, for $u_j=x_1x_2x_3x_7^2$, $u_i=x_1x_2x_4x_7^2$ and $u_k=x_1x_3x_4x_7^2$, all of degree $5$, we have $(u_i:u_j)=x_4 \quad\text{and}\quad (u_k:u_j)=x_4.$ So, $(u_i:u_j)$ divides $(u_k:u_j)$. Hence $\ref{c2}$ fails.

\item
The monomial ideal $I$ given in Example~\ref{one b.e}  satisfies $\ref{c1}$ but does not satisfy $\ref{c2}$.
Indeed, for $u_j=x_1x_2x_3x_4x_5x_7$, $u_i=x_1x_2x_4x_5x_7x_8$ and $u_k=x_2x_4x_5x_7x_8x_9$, all of degree $6$, we have $(u_i:u_j)=x_8 \quad\text{and}\quad (u_k:u_j)=x_8x_9$. So, $(u_i:u_j)$ divides $(u_k:u_j)$.
\end{enumerate}\end{remark}

\section{Non-shellability of grid graphs}\label{shellability}
In this section we show that the independence complex of the grid graph
 $P_{n,m}$ is not shellable when the product $n\cdot m$ is even with $n,m >1$.
In Corollary \ref{totalcutcomplex}, we deduce
that the total $\tfrac{nm}{2}$-cut complex $\Delta_{\tfrac{nm}{2}}^{t}(P_{n,m})$ of $P_{n,m}$, is not shellable. We first recall some definitions from \cite{bayer2025total}.

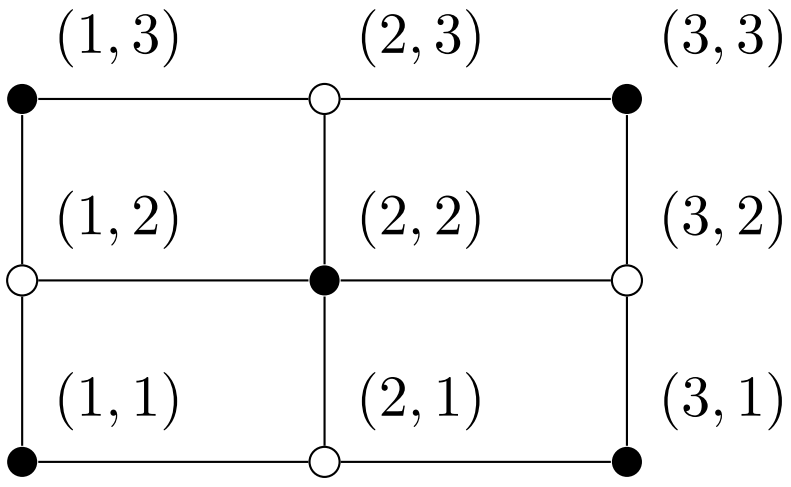
\begin{figure}[h]
\centering
\begin{tikzpicture}[x=2cm, y=1.2cm,
  ev/.style={circle,fill=black,inner sep=2pt},
  od/.style={circle,draw=black,fill=white,inner sep=2pt}]
  \foreach \x in {1,2,3}{
    \foreach \y in {1,2,3}{
      \pgfmathtruncatemacro{\mypar}{mod(\x+\y,2)}
      \ifnum\mypar=0
        \node[ev,label={[font=\small]above right:$(\x,\y)$}] (v\x\y) at (\x,\y) {};
      \else
        \node[od,label={[font=\small]above right:$(\x,\y)$}] (v\x\y) at (\x,\y) {};
      \fi
    }
  }
  \foreach \x in {1,2,3}{\foreach \y in {1,2}{
    \pgfmathtruncatemacro{\yy}{\y+1}
    \draw (v\x\y)--(v\x\yy);}}
  \foreach \y in {1,2,3}{\foreach \x in {1,2}{
    \pgfmathtruncatemacro{\xx}{\x+1}
    \draw (v\x\y)--(v\xx\y);}}
\end{tikzpicture}
\caption{The grid graph $P_{3,3}$. Black vertices have even coordinate sum,
white vertices have odd coordinate sum.}
\label{fig:P33}
\end{figure}

 \begin{definition} Let $G=(V,E)$ be a simple graph.
 \begin{enumerate}
     \item  A subset of vertices $U\subseteq V$ is an
\emph{independent set} if no two elements of $U$ are adjacent. The
\emph{independence complex} of $G$, denoted by $\mathrm{Ind}(G)$,  is the simplicial complex
 with faces are the independent sets of $G$. Equivalently, facets of $\mathrm{Ind}(G)$  are the maximal independent subsets of $G$. For more details, see \cite{cook2012cohen}.
 \item Let $k \geq 1$. The total $k$-cut complex of $G$, denoted by $\Delta_k^t(G)$, is the simplicial complex whose facets are the complements of independent sets of size $k$. Equivalently, $\sigma$ is a face of  $\Delta_k^t(G)$ if and only if $V(G) \backslash \sigma$ contains an independent set of size $k$.
 \end{enumerate}
\end{definition}
\begin{example}\label{ex:P5}
Let $G$ be the path on the vertices $\{1,2,3,4,5\}$ with edges
$e_1=\{1,2\}$, $e_2=\{2,3\}$, $e_3=\{3,4\}$, $e_4=\{4,5\}$ as in Figure~\ref{fig:P5}.

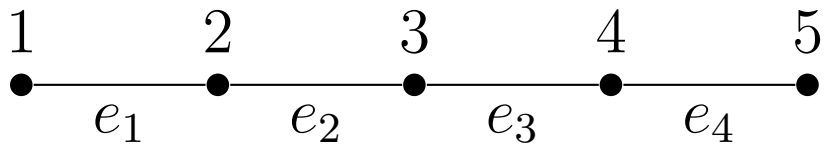
\begin{figure}[ht]
\centering
\begin{tikzpicture}[v/.style={circle,fill,inner sep=1.5pt},scale=1.3]
  \foreach \i in {1,...,5}{\node[v,label=above:$\i$] (\i) at (\i,0) {};}
  \draw (1)--node[below]{$e_1$}(2);
  \draw (2)--node[below]{$e_2$}(3);
  \draw (3)--node[below]{$e_3$}(4);
  \draw (4)--node[below]{$e_4$}(5);
\end{tikzpicture}
\caption{The path $G$ on five vertices.}
\label{fig:P5}
\end{figure}
The maximal independent sets of $G$ are $\{1,3,5\}$, $\{1,4\}$, $\{2,4\}$ and
$\{2,5\}$. Hence
\[
\mathrm{Ind}(G)=\langle\,\{1,3,5\},\ \{1,4\},\ \{2,4\},\ \{2,5\}\,\rangle .
\]
  
The independent sets of size $2$ are $\{1,3\},\{1,4\},\{1,5\},\{2,4\},\{2,5\},$ and $\{3,5\}$. Taking complements,
\[
\Delta_2^t(G)=\langle\, \{2,4,5\},\ \{2,3,5\},\ \{2,3,4\},\ \{1,3,5\},\ \{1,3,4\},\ \{1,2,4\}\,\rangle ,
\]
a pure $2$-dimensional complex with six facets. For instance, $\{1,2,3\}$ is
not a face, since $V\setminus\{1,2,3\}=\{4,5\}$ is not independent. The only
independent set of size $3$ is $\{1,3,5\}$, so $\Delta_3^t(G)=\langle\, \{2,4\}\,\rangle$ is a single edge.
\end{example}
\begin{definition}
Let $n$ and $m$ be positive integers. The grid graph $P_{n,m}$ is the graph with
\begin{align*}
V(P_{n,m}) 
&= \left\{ (x,y) \in \mathbb{Z}^2 \;\middle|\; 1 \le x \le n,\; 1 \le y \le m \right\} \text{ and }\\
E(P_{n,m}) 
&= \left\{ \{(x,y),(x',y')\} \;\middle|\; (x,y),(x',y') \in V(P_{n,m}),\; 
|x' - x| + |y' - y| = 1 \right\}.
\end{align*}
\end{definition}
\begin{example}\label{ex:trivial}\leavevmode
\begin{enumerate}
\item For $n=m=1$, the graph $P_{1,1}$ has a single vertex $(1,1)$ and no edges.
More generally, $P_{1,m}$ is the path on $m$ vertices. For instance,
$P_{1,3}$ has \[ V(P_{1,3})=\{(1,1),(1,2),(1,3)\}  \text{ and }
E(P_{1,3})=\bigl\{\{(1,1),(1,2)\},\{(1,2),(1,3)\}\bigr\}.\]

\item For $n=m=2$, we have
$V(P_{2,2})=\{(1,1),(1,2),(2,1),(2,2)\}$ and
$$
E(P_{2,2})=\bigl\{\{(1,1),(1,2)\},\ \{(1,1),(2,1)\},\
\{(1,2),(2,2)\},\ \{(2,1),(2,2)\}\bigr\}.
$$
Hence $P_{2,2}$ is the $4$-cycle $C_4$. Its bipartition classes are
$\{(1,1),(2,2)\}$ (coordinate sum even) and $\{(1,2),(2,1)\}$ (coordinate sum odd).
\item \label{ex:P33} Let $n=m=3$. Then $P_{3,3}$ has nine vertices and $n(m-1)+m(n-1)=12$ edges, namely
\begin{align*}
&\{(1,1),(2,1)\},\ \{(2,1),(3,1)\},\ \{(1,2),(2,2)\},\\
&\{(2,2),(3,2)\},\ \{(1,3),(2,3)\},\ \{(2,3),(3,3)\},\\
&\{(1,1),(1,2)\},\ \{(1,2),(1,3)\},\ \{(2,1),(2,2)\},\\
&\{(2,2),(2,3)\},\ \{(3,1),(3,2)\},\ \{(3,2),(3,3)\}.
\end{align*}

The four corners have degree $2$, the four remaining boundary vertices have
degree $3$, and the center $(2,2)$ has degree $4$. As a check,
$4\cdot 2+4\cdot 3+4=24=2\cdot 12$.

The graph is drawn in Figure~\ref{fig:P33}. The bipartition classes are
\[
V_{\mathrm{even}}=\{(1,1),(1,3),(2,2),(3,1),(3,3)\},\qquad
V_{\mathrm{odd}}=\{(1,2),(2,1),(2,3),(3,2)\}.
\]
Every edge joins a vertex of $V_{\mathrm{even}}$ to a vertex of $V_{\mathrm{odd}}$,
since its endpoints have coordinate sums of different parity. Note that
$|V_{\mathrm{even}}|=5\neq 4=|V_{\mathrm{odd}}|$, so the two classes have
different sizes. In general, the two bipartition classes of $P_{n,m}$ has equal size if and
only if $nm$ is even.
\end{enumerate}
\end{example}

Before proving the main result of this section, we recall below the definition of shellability  of a simplicial complex for the convenience of the reader. For more details, see \cite{van2008shellable}.

\begin{definition}  Let $\Delta$ be a simplicial complex on vertex set $V$.
\begin{enumerate}
    \item   A simplicial complex $\Delta$ (not necessarily pure) is \emph{shellable} if
its facets can be ordered $F_1,\dots,F_r$ in such a way that, for every
$2\le j\le r$, the complex
\[
\langle F_1,\dots,F_{j-1}\rangle\cap\langle F_j\rangle
\]
is pure of dimension $\dim F_j-1$. Such an ordering is called a
\emph{shelling} of $\Delta$.
\item A graph $G$ is called \emph{shellable} if $\mathrm{Ind}(G)$ is shellable.

\item The \emph{complement complex} of $\Delta$, denoted by $\Delta^{c}$, 
is the complex whose facets
are the complements of the facets of $\Delta$.

\end{enumerate}
\end{definition}

For a facet $F$ of $\Delta$ we write $F^c = V \setminus F$ for its complement, so that the facet ideal of $\Delta^c$ is
$I(\Delta^c) = (x_{F_1^c}, \ldots, x_{F_r^c})$. It is well known that $\Delta$ is shellable  if and only if $I(\Delta^{c})$ has linear
quotients, see \cite[Propositions 4.2 and 4.6]{MR2338712}.

\begin{theorem}\label{indc}
 Let $n,m >1$ be such that $n \cdot m$ is even. Then the independence complex of  $P_{n,m}$ is not shellable.
\end{theorem}   
\begin{proof}
Let   $\Delta=\mathrm{Ind}(P_{n,m})$.
Since $n,m>1$ and $nm$ is even, $P_{n,m}$ is a connected bipartite graph with a Hamiltonian
cycle. By K\"onig's theorem \cite{MR4874150} and the structure of the maximum independent sets of such graphs,
the only independent sets of size $\frac{nm}{2}$ are the two bipartition classes $F_1$ and
$F_2$, and every other facet of $\Delta$ has fewer than $\frac{nm}{2}$ vertices.
Note that $F_1\cap F_2=\emptyset$, $F_1\cup F_2=V(P_{n,m})$, and $\frac{nm}{2}\ge 2$.
Consequently, $\Delta$ has exactly two facets $F_1$ and $F_2$ of maximum dimension $\frac{nm}{2}-1$. 
 Now it suffices to show that $I(\Delta^c)$ does not
have linear quotients. 

The facets $F_1^c$ and $F_2^c$ of $\Delta^c$ satisfy $F_1^c \cap F_2^c = \emptyset$
and $F_1^c \cup F_2^c = V(P_{n,m})$, and they are the facets of $\Delta^c$ of
minimum dimension $\frac{nm}{2} - 1$. Let $v_1$ and $v_2$ be squarefree monomials corresponding to $F_1^{c}$ and $F_2^{c}$, respectively.
Since $v_1$ and $v_2$ are the only minimal generators of $I(\Delta^c)$ of degree
$\frac{nm}{2}$, we have $I(\Delta^c)_{\langle nm/2 \rangle} = (v_1, v_2)$. As $F_1^{c} \cap F_2^{c} = \emptyset$,  the monomials $v_1$ and $v_2$ have no common variable, so $(v_1:v_2)= v_1$ and $(v_2:v_1)=v_2$. Both the colon ideals are not generated by variables because $\mathrm{deg}(v_1)= \mathrm{deg}(v_2)=\frac{nm}{2} \geq 2$. Therefore, $I(\Delta^{c})_{\langle \frac{nm}{2} \rangle}$ does not have linear quotients which implies that $I(\Delta^{c})$ does not have componentwise linear quotients. Hence, by Fact \ref{fact 2.1}~ \ref{lq clq}, $I(\Delta^{c})$ does not have linear quotients. Therefore, $\Delta$ is not shellable.
\end{proof}

Since $P_{n,m}$ is a bipartite graph with no isolated vertices and every vertex has degree $2$,~$3$ or $4$, 
the above result also follows from \cite[Lemma 2.8]{van2008shellable}. However, our proof is different from that in \cite{van2008shellable}. As a noteworthy consequence of the method of proof,  we obtain that the total $\frac{nm}{2}$-cut complex of $P_{n,m}$ is not shellable.
\begin{corollary}\label{totalcutcomplex}
     Let $n,m >1$ be such that $n \cdot m$ is even. Then the  total $\frac{nm}{2}$-cut complex of $P_{n,m}$ denoted by $ \Delta_{\frac{nm}{2}} ^{t} (P_{n,m})$ is not shellable.
\end{corollary}
 \begin{proof}
     By the proof of Theorem~\ref{indc}, the only independent sets of size $nm/2$
are $F_1$ and $F_2$, so $\Delta^t_{nm/2}(P_{n,m}) = \langle F_1^c, F_2^c \rangle$.
Since $F_1^c \cap F_2^c = \emptyset$ and $\dim F_1^c = \dim F_2^c = nm/2 - 1 \ge 1$,
the intersection $\langle F_1^c \rangle \cap \langle F_2^c \rangle = \{\emptyset\}$
is not of dimension $nm/2 - 2$.
Hence, $\Delta^t_{nm/2}(P_{n,m})$ is not shellable.
 \end{proof}
\bibliographystyle{amsplain}
\bibliography{references}
\end{document}